\documentclass[11pt]{amsart}
\usepackage{amsmath, amssymb, amsthm}
\usepackage[normalem]{ulem}
\usepackage{lmodern,microtype}

\usepackage{color}
\usepackage[T1]{fontenc}
\usepackage[utf8]{inputenc}
\newcommand{\Bour}{\operatorname{Bour}}
\newtheorem{theorem}{Theorem}[section]
\newtheorem{example}[theorem]{Example}
\newtheorem{remark}[theorem]{Remark}

\newtheorem{lemma}[theorem]{Lemma}
\newtheorem{proposition}[theorem]{Proposition}
\newtheorem{corollary}[theorem]{Corollary}
\newtheorem{definition}[theorem]{Definition}

\newcommand{\Z}{\mathbb{Z}}

\newcommand{\C}{\mathbb{C}}
\newcommand{\mC}{\mathcal{C}}
\newcommand{\mS}{\mathcal{S}}
\newcommand{\F}{\mathcal{F}}

\newcommand{\gsv}{\operatorname{GSV}}
\newcommand{\mdr}{\operatorname{mdr}}
\newcommand{\Sing}{\operatorname{Sing}}
\newcommand{\Syz}{\operatorname{Syz}}
\newcommand{\PP}{\mathbb{CP}^2}
 \DeclareMathOperator{\Proj}{Proj}

\usepackage[hidelinks]{hyperref}

\title{Freeness of Plane Curves and Singular Schemes of Foliations}
\author[A. V. Andrade]{Aline V. Andrade}
    \address[A. V. Andrade]{ Instituto de Ciências Exatas - Departamento de Matemática, Universidade Federal de Minas Gerais, Av. Antônio Carlos, 6627, 30123-970 Belo Horizonte, MG, Brasil} \email{andradealine@mat.ufmg.br, ORCID 0000-0001-7129-3953}
\author[A. Fern\'andez-P\'erez]{Arturo Fern\'andez-P\'erez}
    \address[A. Fern\'andez-P\'erez]{Instituto de Ciências Exatas - Departamento de Matemática, Universidade Federal de Minas Gerais, Av. Antônio Carlos, 6627, 30123-970 Belo Horizonte, MG, Brasil} \email{fernandez@ufmg.br, ORCID 0000-0002-5827-8828}

\makeatletter
\@namedef{subjclassname@2020}{2020 Mathematics Subject Classification}
\makeatother

\thanks{The first author was partially supported by CNPq universal grant 408974/2023-0. The second author is supported by CNPq, Brazil (PQ grant 306011/2023-9).}
\begin{document}
\begin{abstract}
du Plessis and Wall proved that the total Tjurina number of a reduced plane curve is bounded in terms of its degree and of the minimal degree of a Jacobian syzygy, and the free curves are exactly the curves that attain the upper bound. In this paper, we are interested in the difference between this upper bound and the total Tjurina number of the curve, and we study it in terms of holomorphic foliations leaving the curve invariant. We prove that, for such a foliation, the difference between its Milnor number and its Tjurina number along the curve is determined by the degrees of the foliation and of the curve, the minimal degree of a Jacobian syzygy and the Bourbaki degree of the curve. Moreover, we prove that this difference is the length of the zero scheme of a vector field defining the foliation, seen as a section of a twist of the sheaf of Jacobian syzygies. We identify this zero scheme with the residual of the singular scheme of the foliation with respect to the curve, and prove the equality of the corresponding homogeneous ideals in every degree. When the degree of the foliation equals the minimal degree of a Jacobian syzygy, this scheme is the Bourbaki scheme associated with the chosen syzygy and we recover the numerical characterizations of free and nearly free curves. For free curves with positive exponents, we determine the possible degrees of foliations leaving the curve invariant. Using the GSV-index and the equality case of Carnicer's bound, we prove that if such a foliation has degree equal to the larger exponent and is non-dicritical at the singular points of the curve, then the curve has a linear Jacobian syzygy and all its singularities are quasi-homogeneous. The P\l oski curves show that the non-dicriticality assumption cannot be dropped.
\end{abstract}

\maketitle
\raggedbottom

\section{Introduction}\label{sec:intro}

Let $\mC=V(f)\subset\PP$ be a reduced curve of degree $d$ and let $\Syz(J_f)$ be the graded module of all Jacobian relations for $f$. When $\Syz(J_f)$ is a free module we say that $\mC$ is a free curve, see for instance \cite{D,DS4,DS2}. We denote by $d_1$ the minimal degree of a Jacobian relation for $f$ and assume $d_1>0$. It was proved by du Plessis and Wall in \cite{dPW} that the total Tjurina number of $\mC$ satisfies $\tau(\mC)\le(d-1)(d-d_1-1)+d_1^2$ and, moreover, that the equality holds if and only if $\mC$ is free. Similarly, for $d_1\le d/2$, the curve $\mC$ is nearly free if and only if $\tau(\mC)$ is one less than this bound, see \cite{D}. Thus it is natural to ask: is it possible to interpret the difference between this bound and $\tau(\mC)$ in terms of a foliation leaving $\mC$ invariant?

Free and nearly free curves have been studied mainly with tools from commutative algebra and vector bundles, see for instance \cite{D,DS-jumping,DSe,JNS,MV}. The vector field point of view appears in the eigenscheme approach of \cite{DIMSV23,DS-eigen}. In the local setting, foliations defined by Saito bases and their GSV-indices have recently been used to study analytic invariants of plane curve germs (see \cite{CFH}). In this paper we work on $\PP$ and we use the indices of a foliation along an invariant curve in order to study freeness, that is, the G\'omez-Mont--Seade--Verjovsky index, the Tjurina number of a foliation along an invariant curve and the $\chi$-number introduced in \cite{FS-GB-SM1}, together with Carnicer's bound for the degree of an invariant curve \cite{Carnicer}.

We remark that this is not the first time that foliations are used in order to study the global Tjurina number of a plane curve. Indeed, Esteves and Kleiman proved in \cite{EK-plane} that if $\F$ is a foliation of minimal degree $D$ leaving $\mC$ invariant, then $\tau(\mC)=d(d-D-2)+\deg(Z_{\F}\cap\mC)$, where $Z_{\F}$ denotes the singular scheme of $\F$, and they used this identity to bound $\tau(\mC)$ in terms of $D$ (see also \cite[Proposition 5.2]{EK-one}). The distinction between this minimum and $d_1$ is discussed in \cite[Remark 3.4]{EK-plane}. In the same paper they improved the lower bound, namely, if $\mC$ is invariant by a foliation of degree $D$ and $u$ is the number of singular points of $\mC$ which are not quasi-homogeneous, then $\tau(\mC)\ge(d-1)(d-D-1)+u$, see \cite[Theorem 3.2]{EK-plane}. For curves in the affine plane with quasi-homogeneous singularities, the module of foliations leaving the curve invariant was studied by Camacho and Movasati in \cite{CaMo} and, more recently, Hassanzadeh, Nasrollah Nejad and Simis characterized in \cite{HNS} the quasi-homogeneous isolated singularities in terms of syzygies and foliations. A closely related minimum, expressed in terms of the faithful initial degree of a module of derivations of the coordinate ring, is considered in \cite[Definition 2.5 and Corollary 2.6]{CHPSU}.

A nonzero homogeneous Jacobian relation for $f$ is a homogeneous polynomial vector field $X$ such that $X(f)=0$, and therefore it induces a foliation on $\PP$. However, the coefficients of the associated projective $1$-form can have a common factor. In this case the induced foliation has smaller degree and some components of $\mC$ may not be invariant (see Lemma~\ref{lem:syz} and Example~\ref{ex:drop}). If there is no common factor, then the induced foliation has the expected degree and leaves $\mC$ invariant, and we can compare its singular scheme with $\mC$.
\par Let $\mC=V(f)\subset\PP$ be a reduced curve of degree $d$,
and let $\F$ be a foliation of degree $D$ leaving $\mC$
invariant. We denote by $Z_{\F}$ the singular scheme of $\F$.
The local Tjurina number of $\F$ along $\mC$ at $p$,
denoted by $\tau_p(\F,\mC)$, is the length at $p$ of the
scheme-theoretic intersection $Z_{\F}\cap\mC$. We define
the global Tjurina number of $\F$ along $\mC$ by
\[
\tau(\F,\mC):=
\sum_{p\in\Sing(\F)\cap\mC}\tau_p(\F,\mC),
\]
in analogy with the classical global Tjurina number
\[
\tau(\mC):=
\sum_{p\in\Sing(\mC)}\tau_p(\mC).
\]
The local index formulas of G\'omez-Mont
\cite{Gomez-Mont98} and their extensions in
\cite{FS-GB-SM1,Arturo}, together with the global
GSV-index formula \cite[Proposition 4]{Brunella97},
give
\[
\tau(\F,\mC)=(D+2)d-d^2+\tau(\mC).
\]
This identity was first obtained by Esteves and Kleiman, see \cite[equation (3.3.1)]{EK-plane} and \cite[Proposition 5.2]{EK-one}.

Let $\mu(\F)$ be the length of $Z_{\F}$, that is, the sum of the Milnor numbers of $\F$ at its singular points. We call the difference $\mu(\F)-\tau(\F,\mC)$ the complementary length of $Z_{\F}$ with respect to $\mC$.

In Theorem~\ref{thm:residual} we give a first formula for the complementary length. If $d_1=\mdr(f)$ and $\Bour(\mC)$ is the Bourbaki degree of $\mC=V(f)$, then
\[
\mu(\F)-\tau(\F,\mC)
=\Bour(\mC)+(D-d_1)(D+d_1+1-d).
\]
It follows from the identity of Esteves and Kleiman above, from the equality $\mu(\F)=D^2+D+1$ and from the formula of Jardim, Nasrollah Nejad and Simis for $\Bour(\mC)$ \cite{JNS}.
In particular, for $D=d_1$ the complementary length is $\Bour(\mC)$. In this case, $\mC$ is free if and only if $Z_{\F}\subset\mC$ as schemes, and $\mC$ is nearly free if and only if the complementary length is equal to one. We recall that the Bourbaki ideal of a syzygy of minimal degree was considered by Dimca and Sticlaru in \cite{DS6, DS-jumping}, and that the Bourbaki degree of a curve and its algebraic properties were developed by Jardim, Nasrollah Nejad and Simis in \cite{JNS}.

In Theorem~\ref{thm:residual-scheme} we prove that the formula above comes from an equality of schemes. Let $X\in\Syz(J_f)_D$ be a syzygy with finite eigenscheme and let $\F$ be the foliation induced by $X$. The complementary length is the length of the residual scheme $\operatorname{Res}_{\mC}(Z_{\F})$, that is, of the scheme defined by the ideal quotient $\mathcal I_{Z_{\F}}:\mathcal I_{\mC}$. We prove that
\[
\operatorname{Res}_{\mC}(Z_{\F})=W_X
\]
as schemes, where $W_X$ is the zero scheme of $X$ seen as a section of $\mathcal E(D)$ and $\mathcal E$ is the rank two bundle associated with $\Syz(J_f)$. More precisely, if $I_X$ is the ideal of the maximal minors of $(E\mid X)$, where $E$ is the Euler field, and $\Phi_X$ is the image ideal of $\rho\mapsto\det(E,X,\rho)/(d\,f)$, we prove that $I_X:(f)=\Phi_X$ in $S$, before saturation. Thus the complementary length is the second Chern class $c_2(\mathcal E(D))$. For $D=d_1$ the scheme $W_X$ is the Bourbaki scheme of $\mC$ associated with $X$. In this case, the fact that the Bourbaki scheme is the zero scheme of the section of $\mathcal E(d_1)$ defined by $X$, of length $c_2(\mathcal E(d_1))=\Bour(\mC)$, is due to Dimca and Sticlaru (see \cite[Theorem 5.1 and Remark 5.2]{DS-jumping}) and, under the assumption $2d_1\le d-1$, the identification of the ideals was observed in \cite[Remark 5.1]{DS-eigen}. Our argument extends the determinant calculation in \cite[Theorem 2.5]{DIMSV23} and \cite[Section 5]{DS-eigen} to every degree $D$ with finite eigenscheme. Moreover, part (ii) of Theorem~\ref{thm:residual-scheme} also has a local proof, which combines Saito's criterion with a linkage identity of Simon and Strooker \cite{SS} (see Remark~\ref{rem:local-proof}). Thus for $D=d_1$ we are able to express the local Bourbaki degrees considered in \cite{ALS} in terms of local invariants of the foliation (see Corollary~\ref{cor:local-bour}).

These results are related to the eigenschemes considered in \cite{DIMSV23}. Indeed, if the coefficients of the projective $1$-form associated with a homogeneous vector field have no common factor, then the eigenscheme of the vector field is the singular scheme of the induced foliation (see Section~\ref{sec:foliations}). Therefore the inclusion criterion for free curves above is closely related to the criterion of Di Gennaro, Ilardi, Mir\'o-Roig, Schenck and Vall\`es \cite{DIMSV23}. In \cite{DS-eigen}, Dimca and Sticlaru extended this approach to plus-one generated curves using eigenscheme ideal quotients. For eigenschemes of ternary tensors and their relation with foliations see also \cite{BGV}.

We also describe the complementary length in terms of local invariants. More precisely, if the foliation is non-dicritical along $\mC$ and $\mC$ contains all its local separatrices at the points of $\Sing(\F)\cap\mC$, then this length is the sum of the Milnor numbers of the singularities of $\F$ outside the curve, of the differences $\mu_p(\mC)-\tau_p(\mC)$ and of the $\chi$-numbers introduced in \cite{FS-GB-SM1} (see Proposition~\ref{prop:local-residual}).

Finally, we will deal with free curves. For exponents $1\le d_1\le d_2$, we prove that every degree $D\ge d_2$ occurs and that there is no degree strictly between the exponents. When $d_1<d_2$, the degree $d_1$ occurs precisely when the unique minimal syzygy up to scalar has finite eigenscheme (see Corollary~\ref{cor:gaps}). If $\mC$ is free, then the singular scheme of the foliation induced by an element of a homogeneous basis of $\Syz(J_f)$ is contained in the curve, provided that this foliation has the expected degree (see Proposition~\ref{prop:free}). Using this fact, the global formula for the GSV-index and the equality case in the bound of Carnicer \cite{Carnicer} for the degree of a curve invariant by a non-dicritical foliation (see also Cerveau and Lins Neto \cite{CLN91} and Cano, Corral and Mol \cite{CCM}), we prove in Theorem~\ref{thm:free} that if a foliation of degree $d_2$ leaving the curve invariant is non-dicritical at every singular point of the curve, then $d_1=1$ and every singularity of the curve is quasi-homogeneous. In fact, the foliation is logarithmic and its singular set coincides with that of the curve. In particular, $\mC$ is one of the curves with one-dimensional symmetry studied by du Plessis and Wall in \cite{dPW-sym}.

However, a linear Jacobian syzygy is not enough to ensure that the singularities of the curve are quasi-homogeneous. Indeed, in Example~\ref{ex:nonQH} we give free curves with exponents $(1,d_2)$ and a singularity which is not quasi-homogeneous. For these curves, every foliation of degree $d_2$ which is induced by a syzygy and leaves the curve invariant must be dicritical at the unique singular point of the curve. These are the P\l oski curves of degree at least five (see \cite{D2,Ploski}) and, by \cite[Theorem 8.4]{BGL}, they are the only free curves with a linear Jacobian syzygy and a singularity which is not quasi-homogeneous.

More generally, in Corollary~\ref{cor:log} we express the difference $\mu(\mC)-\tau(\mC)$ in terms of the Bourbaki degree, the degrees $d,d_1$ and the Milnor numbers off the curve for any curve which is invariant by a non-dicritical foliation of degree $d-2$. Combining this with Theorem~\ref{thm:free}, we obtain in Corollary~\ref{cor:free-log} that, for such a foliation, $\mC$ is free with exponents $(1,d-2)$ if and only if $Z_{\F}\subset\mC$ as schemes, and if and only if $\Sing(\F)=\Sing(\mC)$ and all singularities of $\mC$ are quasi-homogeneous. These results should be compared with the criteria of Andrade, Beorchia and Mir\'o-Roig \cite{ABMR}, which are given in terms of the syzygy matrix, and with the classification of free curves with a linear Jacobian syzygy by Beorchia, Gallet and Logar \cite{BGL}.

After this work was completed, we learned that M. Corr\^ea, M. Jardim, S. Marchesi and A. Muniz have independently studied holomorphic foliations leaving a reduced divisor invariant on an arbitrary smooth projective surface, in a work that is now in its final stages of preparation.

We will now give a short overview of the contents of this paper. In Section~\ref{sec:prelim} we fix the notation and we recall the local invariants of plane curves, the numerical criteria for free and nearly free curves and the Bourbaki degree. In Section~\ref{sec:foliations} we recall, with the same notation, the results on foliations that we will need. In Section~\ref{sec:syzygies} we explain how a Jacobian syzygy induces a foliation on $\PP$ and what happens when the coefficients of the associated $1$-form have a common factor. In Section~\ref{sec:tau} we prove the global formulas and we identify the residual scheme. Finally, in Section~\ref{sec:free} we apply these results to free curves and to the dicriticality of the foliations induced by their syzygies.

\section{Free, nearly free and related plane curves}\label{sec:prelim}
In this section we fix the notation and recall the local invariants and the numerical criteria that we will use throughout this work. The degree of a curve will always be denoted by $d$ and the degree of a foliation by $D$.
From now on, we fix the polynomial ring $S = \C[x_0, x_1, x_2]$ and we denote by $\mC=V(f)$ a
reduced plane curve of degree $d$ in the complex projective plane $\PP = \Proj(S)$ defined by a
homogeneous polynomial $f \in S_d$. When we work with vector fields we will also write $x,y,z$ for the homogeneous coordinates $x_0,x_1,x_2$, and we will denote by $E=x\partial_x+y\partial_y+z\partial_z$ the Euler vector field. We put $S_t=0$ for $t<0$.

\subsection{Jacobian relations and exponents}
We follow the conventions of \cite{ABMR}. Exponents denote the degrees of minimal homogeneous generators of the syzygy module.

Given a reduced plane curve $\mC =V(f)$ of degree $d$ we define the {\em Jacobian ideal} $J_f$ of $\mC$ as the homogeneous ideal in $S$ generated by the 3 partial derivatives
$\partial_0 f:=\frac{\partial f}{\partial x_0}$, $\partial_1 f:=\frac{\partial f}{\partial x_1}$ and $\partial_2 f:=\frac{\partial f}{\partial x_2}$, and the {\em Jacobian scheme} $\Sigma_f$ of $\mC=V(f) \subseteq \PP$ is the projective scheme defined by $J_f$, equivalently by its saturation.

We denote by $\Syz(J_f)$ the graded $S$-module of all Jacobian relations for $f$, that is
$$
\Syz(J_f):=\{(a,b,c)\in S ^3\mid a\partial_0 f + b\partial_1 f+ c\partial_2 f = 0 \}.
$$

We identify $(a,b,c)\in\Syz(J_f)$ with the polynomial vector field $X=a\partial_x+b\partial_y+c\partial_z$ on $\C^3$, so that $\Syz(J_f)$ is the module of polynomial vector fields $X$ with $X(f)=0$; such an $X$ has degree $t$ if $a,b,c\in S_t$;
for any $t \ge 0$, we have that $\Syz(J_f)_t$ is a $\C$-vector space of finite dimension.

{The smallest integer $t$ such that $\Syz(J_f)_t\neq0$ is called the minimal degree of a Jacobian syzygy for $f$, and we denote it by $d_1$, by $\mdr(f)$ or by $\mdr(\mC)$.}
We have $E(f)=d\cdot f\ne0$, thus the Euler vector field does not belong to $\Syz(J_f)$.

\begin{definition} Let $\mC =V(f)\subset \PP$ be a reduced plane curve of degree $d$.
We say that $\mC$ is an {\em $m$-syzygy curve} if $\Syz(J_f)$ is minimally generated by $m$ homogeneous syzygies, say $\rho_1,\rho_2, \cdots, \rho_m$ of degrees $d_i= \deg \rho_i$ ordered such that $d_1\leq d_2\leq \cdots \leq d_m $. These degrees are called the {\em exponents} of the curve $\mC$ and $\rho_1,\rho_2, \cdots, \rho_m$ a {\em minimal set of generators} for $\Syz(J_f)$.

When $m=2$, the $S$-module $\Syz(J_f)$ is free of rank $2$, and this is why the curve $\mC$ is called {\em free}, see \cite{D, DS4, DS2}. For $m\geq 3$ the $S$-module $\Syz(J_f)$ is not free, since it has rank two, and the curve $\mC$ is not free. For the relation between Jacobian syzygies and logarithmic vector fields along $\mC$ see \cite{DSe,Saito1}. For free curves we have $d_1+d_2=d-1$ by \cite[Theorem 2.3]{DS6}.
\end{definition}

For $m=3$ there are two classes of $3$-syzygy curves that have been studied recently because of their close relation with free curves:
  \begin{enumerate}
    \item[(i)] {\em Plus-one generated:} these are {$3$-syzygy curves} such that $d_1+d_2=d$; see \cite{Abe, Abe1,ADS, D3,DS6,MP}.
\item[(ii)] {\em Nearly free:} these are {$3$-syzygy curves} such that $d_1+d_2 = d$ and $d_2=d_3$; see \cite{D, D2, DS4, DS2,DS6,MV}.
  \end{enumerate}
  {It is clear that a nearly free curve is plus-one generated, but the converse is not true. A plus-one generated curve is nearly free if and only if $d_2=d_3$.} We use the same module conventions for smooth curves. In particular a smooth conic has three linear Koszul generators and is nearly free in this sense.

\vskip 4mm
\subsection{Local invariants and quasi-homogeneity}
We recall the local invariants that enter the formulas for projective curves.
For a point $p\in\mC$, we choose affine coordinates $x,y$ centered at $p$ and a reduced local equation $f$ of the curve. We denote by $\mathcal O_p$ the local ring of holomorphic function germs at $p$, identified with $\C\{x,y\}$ in these coordinates.

\begin{definition}\label{def: Milnor and Tjurina}
The {\em Milnor number} of the curve $\mC$ at $p$ is
\begin{equation}\label{eq: local Milnor}
\mu_p(\mC)=\dim_\C\mathcal O_p/(f_x,f_y).
\end{equation}

The {\em Tjurina number} of the curve $\mC$ at $p$ is
\begin{equation}\label{eq: local Tjurina}
\tau_p(\mC)=\dim_\C\mathcal O_p/(f,f_x,f_y).
\end{equation}

We have $\tau_p(\mC)\le\mu_p(\mC)$, and both numbers vanish when $p$ is a smooth point of the curve.
\end{definition}

\begin{definition}\label{def: quasi-homogeneous}
A singularity is {\it quasi-homogeneous} if it admits a weighted homogeneous reduced equation in suitable local analytic coordinates. Recall that $f(x,y) =\sum c_{ij}x^iy^j$ is said to be {\em weighted homogeneous} if there exist positive rational numbers $\alpha,\beta,w$ such that $i\alpha+j\beta=w$ for every nonzero coefficient $c_{ij}$.
\end{definition}

We define
$$
\mu (\mC):= \sum _{p\in \Sing(\mC)} \mu _p(\mC)
$$
to be the {\em total Milnor number}.

For a projective plane curve $\mC=V(f)\subset \PP$, it holds:
$$
\deg \Sigma_f = \tau (\mC):= \sum _{p\in \Sing(\mC)} \tau _p(\mC)
$$
where $\Sigma_f$ is the Jacobian scheme. We call $\tau (\mC)$ the {\em total Tjurina number} of $\mC$. The equality with $\deg\Sigma_f$ follows by dehomogenizing $J_f$ and applying Euler's formula.

\vskip 2mm
By Saito's results on weighted homogeneous polynomials, see \cite{S}, it follows that a reduced singular plane curve $\mC$ has a quasi-homogeneous singularity at $p$ if and only if $\mu_p(\mC)=\tau_p(\mC)$.

One has $\mdr(f)=0$ if and only if, after a linear change of coordinates, $f\in\C[x,y]$, i.e. $\mC$ is a union of $d$ concurrent lines. For $d\ge 2$ in this last case, the common point $p$ of the lines is the only singular point of $\mC$, and it is quasi-homogeneous, since in affine coordinates centered at $p$ the local equation is a homogeneous polynomial in two variables.
Throughout the numerical results we assume $d_1>0$. Removing common factors from a projective form can still give a foliation of degree zero.

\subsection{Numerical criteria}
We have the following results relating the global Tjurina number $\tau(\mC)$ to $\mdr(f)$.

\begin{theorem}\label{thm:dPW}
Let $\mC=V(f)\subset\PP$ be a reduced curve of degree $d$ and let $d_1=\mdr(f)$, with $d_1\ge 1$. Then the following assertions hold.
\begin{enumerate}
\item[(i)] The global Tjurina number satisfies
\begin{equation}\label{first bound}
(d-1)(d-d_1-1)\le \tau(\mC)\le (d-1)(d-d_1-1)+d_1^2.
\end{equation}
Moreover, if $\tau(\mC)= (d-1)(d-d_1-1)+d_1^2$, then the curve $\mC$ is free, and every free curve satisfies this equality and $d>2d_1$;
\item[(ii)] If, in addition, we have $2d_1\ge d$, then:
\begin{equation}\label{second bound}
\tau(\mC) \le \frac {d(d - 1)}{2}-d_1^2 + d_1(d - 2).
\end{equation}
\item[(iii)] If $d_1\le d/2$, then $\mC$ is nearly free if and only if
\begin{equation}\label{TauNearly}
\tau(\mC)=(d-1)(d-d_1-1)+d_1^2-1.
\end{equation}
\item[(iv)] The equality $\tau(\mC)=(d-1)(d-d_1-1)$ holds if and only if $\mC$ is a $3$-syzygy curve and $d_2=d_3=d-1$.

\end{enumerate}
\end{theorem}

\begin{proof}
    See \cite[Theorem 3.2]{dPW}, \cite[Theorem 1.3, Corollary 1.2]{D} and \cite[Theorem 3.5]{DS6}. We obtain the refined bound in (2) by subtracting $\binom{2d_1+2-d}{2}$ from the upper bound in (1). Note that if $2d_1>d$, then $2d_1+2-d\ge3$, and this correction is at least three. Thus the equality in (3) cannot hold when $2d_1>d$. For (4), we can apply the cited result of Dimca and Sticlaru to non-free curves of degree at least three. A free curve cannot attain the lower bound since $d_1>0$. For a smooth curve by the Koszul resolution we have three exponents equal to $d-1$ and the lower bound is zero. The same holds for a smooth conic.
\end{proof}

\begin{example}\label{ex:numerical-criteria}
The triangle $\mC_1=V(x_0x_1x_2)$ has $d=3$, $d_1=1$ and $\tau(\mC_1)=3$, attaining the upper bound of Theorem~\ref{thm:dPW}. For $\mC_2=V(x_1(x_0x_2+x_1^2))$ the corresponding values are $d=3$, $d_1=1$ and $\tau(\mC_2)=2$. Thus $\tau(\mC_2)$ attains the lower bound and is one less than the upper bound. Thus both the free and the nearly free equalities occur for the same values of $d$ and $d_1$.
\end{example}

\subsection{The Bourbaki degree}
We will use the Bourbaki degree to measure the difference from the upper bound in \eqref{first bound}. In \cite[Section 5]{DS-jumping} Dimca and Sticlaru considered the Bourbaki ideal of a syzygy of minimal degree, see also \cite[Section 3]{DS6} and \cite{DS-Fitting}. We follow the definition of Jardim, Nasrollah Nejad and Simis \cite{JNS}. We distinguish their Bourbaki degree for curves from the graded-module Bourbaki number considered in \cite{HKS}. For local Bourbaki degrees and further results on prescribed Bourbaki degree see \cite{ALS}.

Let us choose a nonzero syzygy $\rho_1$ of minimal degree $d_1$. We have the associated Bourbaki sequence
\begin{equation}\label{eq:bour-sequence}
0\longrightarrow S(-d_1)\overset{\rho_1}{\longrightarrow}
\Syz(J_f)\longrightarrow B_{\rho_1}(d_1-d+1)\longrightarrow0.
\end{equation} Here we denote by $B_{\rho_1}$ the Bourbaki ideal, that is, the image of the map $\rho\mapsto\det(E,\rho_1,\rho)/(d\,f)$, with the grading shift suppressed. See Lemma~\ref{lem:phi}. Indeed, if $\rho$ is a homogeneous syzygy of degree $t$, then $\det(E,\rho_1,\rho)$ has degree $1+d_1+t$, and dividing by $d\,f$ we obtain an element of degree $t+d_1-d+1$. Thus we have the shift in \eqref{eq:bour-sequence}.
For a non-free curve, $B_{\rho_1}$ is a homogeneous perfect ideal of codimension two. The degree of its projective zero scheme is independent of the chosen syzygy of minimal degree. For a free curve the quotient is free of rank one, and the corresponding ideal is $S$. We take the degree of the empty scheme to be zero. With this convention, the Bourbaki degree is
\begin{equation}\label{eq:bour-definition}
\Bour(\mC):=\deg(S/B_{\rho_1}).
\end{equation}
The numerical formula of \cite[Theorem 2.1 and equation (11)]{JNS}, translated from their curve degree $d+1$ to our curve degree $d$, reads
\begin{equation}\label{eq:bour-formula}
\Bour(\mC)=(d-1)^2-d_1(d-d_1-1)-\tau(\mC).
\end{equation}
In particular, $\Bour(\mC)=0$ if and only if $\mC$ is free, and $\Bour(\mC)=1$ if and only if $\mC$ is nearly free (for the latter see \cite[Proposition 2.18]{JNS}). In Section~\ref{sec:tau} we will interpret $\Bour(\mC)$ using the singular scheme of a foliation of degree $d_1$ leaving $\mC$ invariant, whenever such a foliation exists.
Moreover, by \cite[Theorem 5.1 and Remark 5.2]{DS-jumping}, the ideal $B_{\rho_1}$ is saturated and $V(B_{\rho_1})$ is the zero scheme of the section of $\mathcal E(d_1)$ defined by $\rho_1$, where $\mathcal E$ is the sheaf associated with $\Syz(J_f)$ (see Section~\ref{sec:tau}). In particular, $\Bour(\mC)=c_2(\mathcal E(d_1))$.

\begin{example}\label{ex:bour-values}
For the triangle $V(xyz)$ we have $d=3$, $d_1=1$ and $\tau=3$, and therefore its Bourbaki degree is zero. The curve $V(y(xz+y^2))$ has $d=3$, $d_1=1$ and two nodes, thus $\tau=2$ and its Bourbaki degree is one. Thus this curve is nearly free with exponents $(1,2,2)$.
\end{example}

\section{Preliminaries on plane foliations}\label{sec:foliations}
In this section we recall the definitions and the results on holomorphic foliations on $\PP$ that will be used in the proofs. We keep the notation for curves and local rings fixed in Section~\ref{sec:prelim}, and we introduce the corresponding invariants of a foliation and of its intersection with an invariant curve.
\subsection{Projective foliations and invariant curves}
We describe foliations on $\PP$ by homogeneous vector fields modulo multiples of the Euler vector field. Note that the degree of a foliation is always computed after removing the common factors of the coefficients of the associated projective $1$-form.

Recall that a holomorphic foliation $\F$ of degree $D$ on $\PP$ is given, in homogeneous coordinates $[x:y:z]$, by a homogeneous polynomial vector field
\[
X=P\,\partial_x+Q\,\partial_y+R\,\partial_z,\qquad P,Q,R\in S_D,
\]
which is not a multiple of the Euler vector field $E=x\partial_x+y\partial_y+z\partial_z$ and is such that the coefficients of the $1$-form
\[
\omega_X:=i_E\, i_X\,(dx\wedge dy\wedge dz)
\]
have no common factor. Equivalently, we can define $\F$ by a $1$-form $\omega$ with homogeneous coefficients of degree $D+1$ without common factors and such that $i_E\omega=0$, and every such $\omega$ is of the form $\omega_X$ for some $X$ as above. Note that the vector field $X$ is determined by $\F$ up to a nonzero constant factor and up to the addition of $hE$ with $h\in S_{D-1}$. The singular scheme $Z_{\F}$ of $\F$ is the scheme defined by the coefficients of $\omega_X$, and its support is the finite set $\Sing(\F)$ of the singular points of $\F$. In local coordinates centered at a singular point $p$, we write a local vector field defining $\F$ as $P\partial_x+Q\partial_y$, and the Milnor number of $\F$ at $p$ is
\[
\mu_p(\F):=\dim_\C\mathcal O_p/(P,Q).
\] We set $\mu_p(\F)=0$ at regular points.
The total Milnor number satisfies
\begin{equation}\label{eq:milnor}
\mu(\F):=\sum_{p\in\Sing(\F)}\mu_p(\F)=D^2+D+1,
\end{equation}
as follows from the global singularity formula or directly by computing $c_2(T_{\PP}(D-1))$ from the Euler sequence. See also \cite{Brunella-book}.

\begin{definition}
    Let $\F$ be a holomorphic foliation of degree $D$ on $\PP$. A reduced algebraic curve $\mC=V(f)$ is \emph{$\F$-invariant} if $X(f)\in(f)$, that is, if $X(f)=g\,f$ for some $g\in S_{D-1}$; equivalently, $\omega\wedge df =f\eta$, where $\eta$ is a 2-form with homogeneous coefficients of degree $D$. Note that this condition does not depend on the choice of the vector field $X$ defining $\F$. Indeed, $X$ is determined up to a nonzero constant and up to the addition of $hE$ with $h\in S_{D-1}$, and $(X+hE)(f)=X(f)+d\,hf$.

\end{definition}

A \textit{separatrix} through a singular point is a germ of an irreducible invariant curve, allowed to be formal. A point $p\in\Sing(\F)$ is \emph{dicritical} if $\F$ has infinitely many separatrices through $p$, and \emph{non-dicritical} otherwise. We say that $\F$ is non-dicritical along $\mC$ if it is non-dicritical at every point of $\Sing(\F)\cap\mC$. A non-dicritical germ $\F$ at $p$ is a \emph{generalized curve} if no saddle-node appears in its reduction of singularities \cite{CLS84}, and it is \emph{of second type} if every saddle-node of its reduction has its weak separatrix not contained in the exceptional divisor \cite{Mattei-Salem}; generalized curves are of second type. If $\F$ is a non-dicritical generalized curve and $\mS$ is the union of its separatrices, then $\mu_p(\F)=\mu_p(\mS)$, see \cite{CLS84}.

We shall use the following bound for the degree of an invariant curve.

\begin{theorem}\label{thm:carnicer}
Let $\F$ be a foliation of degree $D$ on $\PP$ and let $\mC=V(f)$ be a reduced $\F$-invariant algebraic curve of degree $d$, and assume that $\F$ has non-dicritical singularities on $\mC$. Then
\begin{enumerate}
\item[(i)] $d\le D+2$.
\item[(ii)] If $d=D+2$, then $\F$ is defined by a closed logarithmic $1$-form $\sum_i\lambda_i\,df_i/f_i$, where $f=\prod f_i$ is the decomposition into irreducible factors, $\lambda_i\in\C^*$ and $\sum_i\lambda_i\deg f_i=0$. Moreover, $\F$ is a generalized curve at every point $p\in\Sing(\F)\cap \mC$, and $\mC$ contains all the local separatrices of $\F$ at $p$.
\end{enumerate}
\end{theorem}
\begin{proof}
The inequality $d\le D+2$ was proved by Carnicer in \cite{Carnicer} (see also \cite{CLN91}). For $d=D+2$, both the logarithmic description and the assertion about generalized curves and their full sets of separatrices follow from \cite[Theorem 3]{CCM}. For the logarithmic description see also \cite[Proposition 10]{Brunella97} and \cite[Theorem 1.4]{Cerveau14}. For further background see \cite{Cano-Corral,CLN-log}.
\end{proof}

\begin{example}\label{ex:carnicer}
Let $\mC=V(xyz)$ and let $\F$ be the foliation of degree one induced by
\[
Y=(1+\sqrt2)x\partial_x-\sqrt2y\partial_y-z\partial_z.
\]
The singular points of $\F$ are the three vertices of the triangle. Since the quotients of the eigenvalues do not belong to $\mathbb Q_{>0}$, these singularities are reduced and non-dicritical. At each vertex the curve is the union of the two separatrices, and we have $d=3=D+2$. Moreover, the logarithmic form associated with $\F$ is a nonzero constant multiple of
\[
(1-\sqrt2)\frac{dx}{x}-(2+\sqrt2)\frac{dy}{y}+(1+2\sqrt2)\frac{dz}{z}.
\]
Note that the sum of its residues is zero, as in the equality case of Theorem~\ref{thm:carnicer}.
\end{example}

\subsection{Singular schemes and eigenschemes}
In this subsection we explain the relation between the singular scheme of a foliation on $\PP$ and the eigenschemes used by Di Gennaro, Ilardi, Mir\'o-Roig, Schenck and Vall\`es in \cite{DIMSV23} to study free curves. Therefore we will see that the Tjurina number of a foliation along an invariant curve is the length of the intersection of an eigenscheme with the curve.

Let $X=P\partial_x+Q\partial_y+R\partial_z$, with $P,Q,R\in S_D$, and let $\Omega=dx\wedge dy\wedge dz$. We define the eigenscheme $\Gamma_X$ of $X$ to be the projective scheme defined by the maximal minors of the matrix
\[
M_X=
\begin{pmatrix}
x&P\\
y&Q\\
z&R
\end{pmatrix}.
\]
We write $I_X$ for the homogeneous ideal generated by
\[
xQ-yP,\qquad xR-zP,\qquad yR-zQ.
\]
With our convention the coefficient vector of $\omega_X=i_Ei_X\Omega$ is $X\times E$. If $\Gamma_X$ is finite, then these coefficients have no nonconstant common factor. Therefore $X$ induces a foliation $\F$ of degree $D$ and we have
\begin{equation}\label{eq:eigen-singular}
\Gamma_X=Z_{\F}
\end{equation}
as schemes. Indeed, on the chart $z=1$, both ideal sheaves are generated by
\[
P(x,y,1)-xR(x,y,1),\qquad
Q(x,y,1)-yR(x,y,1),
\]
which are the coefficients of the induced affine vector field, and we can use the same argument on the other charts. In particular, the two schemes have the same multiplicity at each point.

When $\Gamma_X$ is finite, by the determinantal height bound we have that $I_X$ has height two. By Hilbert--Burch, $S/I_X$ is Cohen--Macaulay of dimension one, thus $I_X$ is saturated. Sheafifying the resolution and twisting we obtain
\[
0\longrightarrow
\mathcal O_{\PP}(-1)\oplus\mathcal O_{\PP}(-D)
\overset{M_X}{\longrightarrow}\mathcal O_{\PP}^{3}
\longrightarrow\mathcal I_{\Gamma_X}(D+1)
\longrightarrow0.
\]
We denote by $H$ the hyperplane class. Comparing the coefficients of $H^2$ in the Chern characters of both sides of this resolution, we have $\frac12(D+1)^2-\operatorname{length}(\Gamma_X)=-\frac12(1+D^2)$. Thus the length of $\Gamma_X$ is $D^2+D+1$ and, by \eqref{eq:eigen-singular}, this is the total Milnor number in \eqref{eq:milnor}. Note that $\Gamma_X$ is unchanged by adding a multiple of $E$ to $X$ or by rescaling $X$ by a nonzero constant, while the Jacobian scheme $\Sigma_f$ of an invariant curve, whose length is $\tau(\mC)$, depends only on the curve.

In \cite[Theorem 2.5]{DIMSV23}, Di Gennaro, Ilardi, Mir\'o-Roig, Schenck and Vall\`es proved the following criterion for freeness. Let $X\in\Syz(J_f)$ be a syzygy of degree $D\ge1$ with finite eigenscheme $\Gamma_X$ and assume that $d\ge D+1$. Then
\[
\Gamma_X\subset\mC
\quad\Longleftrightarrow\quad
\mC\text{ is free with exponents }(D,\ d-D-1).
\]
Note that the two exponents are not necessarily ordered. In \cite{DS-eigen} this criterion is stated with the additional assumption $2D\le d-1$, so that $D$ is the smaller exponent. We will discuss the relation between this criterion and Theorem~\ref{thm:residual} after \eqref{eq:eigen-tjurina-length}.
For the forward implication, from $\Gamma_X\subset\mC$ we have $f\in I_X$ by saturation. By \cite[Lemma 2.2]{DIMSV23} there is a vector field $Y$ of degree $d-D-1$ such that
\[
\det(E,X,Y)=cf,\qquad c\in\C^*;
\]
then, by the invariance of $\mC$ and the finiteness of $\Gamma_X$, the vector field $Y$ is tangent to the curve, and so we can apply Saito's criterion. Indeed, at the generic point of each component, $E,X$ are independent and tangent to the affine cone, and $Y$ lies in their span. Conversely, if the curve is free with the indicated exponents, then $X$ extends to a basis. To see this, the only case to check is when $D$ is the larger of two distinct exponents. The coefficient of the generator of degree $D$ is a constant and cannot vanish, since otherwise $X$ would have a nonconstant common factor. By Saito's determinant we have $f\in I_X$.

In the case of pencils, the authors of \cite{DIMSV23} use the canonical derivation
\[
\delta_{g,h}=(\nabla g\times\nabla h)\cdot\nabla.
\]
The derivation $\delta_{g,h}$ annihilates $g$ and $h$, thus it also annihilates the products of members of the pencil generated by $g^a$ and $h^b$, where $a\deg g=b\deg h$. Under the hypotheses of \cite[Theorem 3.6]{DIMSV23}, the containment of the eigenscheme gives free curves, and for this we do not need any assumption of quasi-homogeneity on the singularities.

With our notation, by the identification \eqref{eq:eigen-singular} we obtain
\begin{equation}\label{eq:eigen-tjurina-length}
\tau(\F,\mC)=\operatorname{length}(\Gamma_X\cap\mC).
\end{equation}
In this paper we consider the complementary length also when it is positive. By Theorem~\ref{thm:residual} we have
\begin{align*}
\operatorname{length}(\Gamma_X)
&-\operatorname{length}(\Gamma_X\cap\mC)\\
&=\Bour(\mC)+(D-d_1)(D+d_1+1-d).
\end{align*}
In particular, for $D=d_1$ this length is the Bourbaki degree, and it is zero if and only if $\mC$ is free, which is the criterion above in the case of minimal degree. On the other hand, if $\mC$ is a free curve with exponents $d_1,d_2$, then $d=d_1+d_2+1$ and we have
\[
\operatorname{length}(\Gamma_X)
-\operatorname{length}(\Gamma_X\cap\mC)
=(D-d_1)(D-d_2).
\]
Thus the complementary length is zero when $D$ is one of the exponents, provided that the chosen vector field induces a foliation of degree $D$ leaving the whole curve invariant. For a vector field of another degree which is tangent to the curve, the complementary length is not zero in general, that is, the eigenscheme is not necessarily contained in the curve, even if the curve is free.

The complementary length can also be described locally. In Proposition~\ref{prop:local-residual} we will write it as a sum of Milnor numbers of the foliation at the points outside the curve, of the differences $\mu_p(\mC)-\tau_p(\mC)$ and of $\chi$-numbers. For this decomposition we will assume that the foliation is non-dicritical along the curve and that the curve contains all its local separatrices. We do not need these assumptions for \eqref{eq:eigen-singular} and \eqref{eq:eigen-tjurina-length}.

Finally, note that the assumption that $\Gamma_X$ is finite cannot be removed. Indeed, if the minors of $M_X$ have a nonconstant common factor, then the eigenscheme contains a curve. After removing this factor, the degree of the induced foliation changes and some components of $\mC$ may not be invariant (see Lemma~\ref{lem:syz} and Example~\ref{ex:drop}).

\subsection{Indices and the Tjurina number of a foliation}
Now we will recall the indices of a foliation along an invariant curve and the local identities that we will use in the proofs of the global results.
For $p\in\Sing(\F)\cap \mC$ we denote by $\gsv_p(\F,\mC)$ the G\'omez-Mont--Seade--Verjovsky index of $\F$ relative to $\mC$ at $p$ (see \cite{Brunella97,GSV-paper}). If $\mC$ is $\F$-invariant, then by the global index formula in \cite[Proposition 4]{Brunella97} we have
\begin{equation}\label{eq:sumGSV}
\sum_{p\in\Sing(\F)\cap \mC}\gsv_p(\F,\mC)=(D+2)d-d^2 ,
\end{equation}
where $D=\deg\F$ and $d=\deg \mC$.

Here we take the index along the entire reduced germ, which may have several branches. At a non-dicritical singularity the index is nonnegative, see \cite[Proposition 6]{Brunella97}. If $p\in\Sing(\F)$ is a smooth point of $\mC$, the index is strictly positive even without non-dicriticality. Indeed, for $\mC=\{v=0\}$ let us write the local field as $A(u,v)\partial_u+vB(u,v)\partial_v$. Then we have $\gsv_p(\F,\mC)=\operatorname{ord}_0 A(u,0)>0$, since $A(0,0)=0$ and the singularity is isolated.

Let $\F$ be defined near $p$ by $P\partial_x+Q\partial_y$ and let $f$ be a reduced local equation of an invariant curve $\mC$. Following \cite{FS-GB-SM1,Arturo}, we define the \emph{local Tjurina number of $\F$ along $\mC$ at $p$} to be
\[
\tau_p(\F,\mC):=\dim_\C\mathcal O_p/(f,P,Q).
\]
Note that $\tau_p(\F,\mC)$ is the length at $p$ of the scheme-theoretic intersection $Z_{\F}\cap\mC$, and the global Tjurina number defined in Section~\ref{sec:intro} is the sum of these local lengths over $\Sing(\F)\cap\mC$. We have $\tau_p(\F,\mC)=0$ at regular points of $\F$.
Recall that we introduced $\mu_p(\mC)$ and $\tau_p(\mC)$ in Definition~\ref{def: Milnor and Tjurina}. Comparing the quotients that define $\tau_p(\F,\mC)$ and $\mu_p(\F)$ we have
\begin{equation}\label{eq:tauleqmu}
\tau_p(\F,\mC)\le\mu_p(\F),\qquad\text{with equality if and only if } f\in(P,Q)\mathcal O_p .
\end{equation}
By the extension of G\'omez-Mont's formula \cite{Gomez-Mont98} given in \cite[Proposition 6.2]{FS-GB-SM1} we have, for every reduced $\F$-invariant curve $\mC$,
\begin{equation}\label{eq:tauGSV}
\tau_p(\F,\mC)=\gsv_p(\F,\mC)+\tau_p(\mC).
\end{equation}
In \cite[Section 3]{FS-GB-SM1} the authors introduce the \emph{$\chi$-number} $\chi_p(\F)\in\Z_{\ge0}$ of a germ of foliation, defined from the multiplicities $\nu_q(\F)$ and the tangency excesses $\xi_q(\F)$ of the infinitely near points $q$ of the reduction of singularities of $\F$, and prove \cite[Proposition 3.1]{FS-GB-SM1} that $\chi_p(\F)=0$ whenever $\F$ is of second type; in particular $\chi_p(\F)=0$ if $\F$ is a generalized curve at $p$. More explicitly, with $\mathcal I_p(\F)$ denoting the infinitely near points of the reduction, including $p$, one has
\[
 \chi_p(\F)=\sum_{q\in\mathcal I_p(\F)}\nu_q(\F)\xi_q(\F)-\xi_p(\F).
\] The result we shall need is \cite[Corollary B]{FS-GB-SM1}: \emph{if $\F$ is non-dicritical at $p$ and $\mC$ is the union of all the separatrices of $\F$ at $p$, including formal ones, then}
\begin{equation}\label{eq:corB}
\mu_p(\F)-\tau_p(\F,\mC)=\mu_p(\mC)-\tau_p(\mC)+\chi_p(\F),
\end{equation}
where $\mu_p(\mC)$ is the Milnor number of $(\mC,p)$. See also \cite[Theorem 7.1]{FS-GB-SM1} for a global version of \eqref{eq:corB} on $\PP$, and \cite[Theorem 7.5]{Arturo} for formulas and bounds for the global Tjurina number $\tau(\F,\mC)$ when $\mC$ is irreducible and $D,d\ge 2$.

\section{From Jacobian syzygies to projective foliations}\label{sec:syzygies}

The foliations used in the results below are induced by Jacobian syzygies of the corresponding curves. In this section we make precise the relation between the foliations leaving a curve invariant and the Jacobian syzygies of that curve. We call a nonzero polynomial vector field \emph{primitive} if its coefficients have no nonconstant common factor. This does not imply that the coefficients of its projective $1$-form are relatively prime.

One of the directions is easy to see. Let $\mC=V(f)\subset\PP$ be a reduced curve of
degree $d$ and let $\F$ be a foliation of degree $D$ defined by a homogeneous
vector field
\[
  X = P\frac{\partial}{\partial x}+Q\frac{\partial}{\partial y}
      +R\frac{\partial}{\partial z},
  \qquad P,Q,R\in S_{D}.
\]
The curve $\mC$ is $\F$-invariant if and only if
$X(f)=Pf_{x}+Qf_{y}+Rf_{z}$ belongs to the ideal $(f)$, say $X(f)=g\,f$ with
$g\in S_{D-1}$.  Since $E(f)=d\,f$ for the Euler vector field $E$, the field
$X'=X-\frac{g}{d}E$ then satisfies $X'(f)=0$, and it defines the same
foliation as $X$, because $i_{E}i_{X'}\Omega=i_{E}i_{X}\Omega$.  Thus every
foliation leaving $\mC$ invariant is defined by an element of $\Syz(J_f)$ of
the same degree, and in particular we have
\[
  \mdr(\mC)\le\deg\F .
\]

Conversely, a nonzero element $X\in\Syz(J_f)$ of degree $a$ determines a foliation, namely the one defined by the $1$-form $\omega_{X}=i_{E}i_{X}\Omega$, whose coefficients are homogeneous of degree $a+1$ and satisfy $i_{E}\omega_{X}=0$. However, these coefficients may have a nonconstant common factor $h$. In this case the foliation $\F_{X}$ is defined by $\omega_{X}/h$ and has degree $a-\deg h$, which is strictly smaller than $a$, and the curve $\mC$ is not necessarily $\F_{X}$-invariant. Indeed, the argument above only gives a foliation leaving invariant the subcurve $\{f/\gcd(f,h)=0\}$, which may be a proper part of $\mC$. On the other hand, if the coefficients of $\omega_{X}$ have no common factor or, equivalently, if the projective eigenscheme of $X$ is finite, then the degree is preserved and $\mC$ is $\F_{X}$-invariant. We will state this assumption explicitly whenever it is needed. More precisely, we have the following result.

\begin{lemma}\label{lem:syz}
Let $\mC=V(f)\subset\PP$ be a reduced curve of degree $d$.
\begin{enumerate}
\item[(i)] Let $\F$ be a foliation of degree $D$ on $\PP$ leaving $\mC$ invariant, defined by a homogeneous vector field $X$ of degree $D$. Then $X(f)=g\,f$ with $g\in S_{D-1}$, and
\[
X':=X-\frac{g}{d}\,E
\]
is a nonzero element of $\Syz(J_f)$ of degree $D$ which also defines $\F$. In particular, $\mdr(f)\le\deg\F$.
\item[(ii)] Conversely, let $X\in\Syz(J_f)$ be nonzero of degree $a$ and let $h$ be the greatest common divisor of the coefficients of $\omega_X$, so that $\omega_X=h\,\omega'$ and $\omega'$ defines a foliation $\F_X$ of degree $a-\deg h$. Then $X=hX'+gE$ for a homogeneous vector field $X'$ defining $\F_X$ and some $g\in S_{a-1}$, and $h$ divides $g\,f$. If $\gcd(h,f)=1$ and, in particular, if the projective eigenscheme of $X$ is finite, then $\mC$ is $\F_X$-invariant; in general every component of $\mC$ whose equation does not divide $h$ is $\F_X$-invariant.
\item[(iii)] If $X$ in (ii) is primitive, then $h$ divides $f$ and the components lost after dividing $\omega_X$ by $h$ are precisely those of $V(h)$. If $\mC$ is free and $\{X_1,X_2\}$ is a basis of $\Syz(J_f)$ with $\deg X_i=d_i$, then for each $i$ either $\F_{X_i}$ has degree exactly $d_i$ and leaves $\mC$ invariant, or $\omega_{X_i}=h\,\omega'$ with $h$ a nonconstant divisor of $f$; in the latter case $\F_{X_i}$ has degree $d_i-\deg h$ and leaves invariant the curve $\{f/h=0\}$.
\end{enumerate}
\end{lemma}

\begin{proof}
\noindent\emph{First assertion.} Since $\mC$ is $\F$-invariant, we have $X(f)=g f$ for some homogeneous polynomial $g$ of degree $D-1$. Since $E(f)=d f$, it follows that $X'(f)=gf-\frac{g}{d}\,E(f)=gf-gf=0$, that is, $X'$ is an element of $\Syz(J_f)$ which is homogeneous of degree $D$. Note that $X'\ne0$, because $X$ is not a multiple of $E$. Moreover, we have $i_E i_{X'}\Omega=i_E i_X\Omega=\omega_X$, where $\Omega=dx\wedge dy\wedge dz$, and $X'$ defines $\F$.

\noindent\emph{Second assertion.} Let $X\in\Syz(J_f)$ be a nonzero element of degree $a$. First note that $X$ is not a multiple of $E$. Indeed, if $X=hE$ then $X(f)=d h f\ne0$. Therefore $\omega_X=i_Ei_X\Omega$ is a nonzero $1$-form with homogeneous coefficients of degree $a+1$ and such that $i_E\omega_X=0$. We write $\omega_X=h\,\omega'$, where $h$ is the greatest common divisor of the coefficients of $\omega_X$. Then $\omega'$ defines a foliation $\F_X$ of degree $a-\deg h$, and we have $\omega'=\omega_{X'}$ for some homogeneous vector field $X'$ of degree $a-\deg h$. Since $i_Ei_{X-hX'}\Omega=0$, we have $X-hX'=gE$ for some polynomial $g$. Applying this equality to $f$ we obtain $0=X(f)=h\,X'(f)+d\,g f$, and therefore $h$ divides $g f$ and $X'(f)=-d\,gf/h$. If $\gcd(h,f)=1$, then $h\mid g$ and $X'(f)\in(f)$, that is, $\mC$ is $\F_X$-invariant. In general, we write $f=f_1f_2$ with $f_1=\gcd(f,h)$. Since $f$ is reduced, $\gcd(f_1,f_2)=1$; moreover $\gcd(h/f_1,f_2)=1$, because an irreducible common factor of $h/f_1$ and $f_2$ would divide both $h$ and $f$, and therefore $f_1$, and would then appear twice in $f$. From $h\mid g f_1f_2$ we have $(h/f_1)\mid g f_2$, thus $(h/f_1)\mid g$. Thus $X'(f_1f_2)=-d\,g'f_2$ with $g'=g/(h/f_1)\in S$. Writing $X'(f_1f_2)=X'(f_1)f_2+f_1X'(f_2)$, we have that $f_2$ divides $f_1X'(f_2)$, and therefore $X'(f_2)\in(f_2)$, thus every component of $\{f_2=0\}$ is $\F_X$-invariant.

\noindent\emph{Third assertion.} If $X$ is primitive, then $\gcd(h,g)=1$, since a common factor would divide every coefficient of $X$. Therefore $h\mid f$. If $q$ is an irreducible factor of $h$, then $q\nmid g(f/h)$ because $f$ is reduced. Thus $q\nmid X'(f)$, and $V(q)$ is not invariant. Every member of a homogeneous basis is primitive, since division by a nonconstant common factor would give a syzygy with a nonpolynomial coefficient in that basis. In the free case, by Saito's criterion we have $\det(E,X_1,X_2)=c\,f$ with $c\in\C^*$, which also gives $h\mid f$ directly by expansion along the remaining column.
\end{proof}

\begin{example}\label{ex:drop}
Let $\mC=V(f)\subset\PP$ be the quartic
\[
  f=x\,(y+z)\,(xz+y^{2}),
\]
that is, the union of a smooth conic, its tangent line $x=0$ at $[0:0:1]$ and the secant line $y+z=0$.  The singularities of $\mC$ are a tacnode $A_{3}$ and three nodes, and therefore $\tau(\mC)=6$. The curve has no constant syzygy. Moreover, a linear field $L$ tangent to all components would satisfy $L(x)=ax$, $L(y+z)=b(y+z)$ and $L(xz+y^2)=c(xz+y^2)$, and comparing coefficients we have $L=aE$. Thus there is no nonzero linear syzygy. A quadratic syzygy is
\[
 T=(xy+2xz+y^2)\partial_y-(xz+3y^2+2yz)\partial_z .
\]
Indeed, we have $T(x)=0$, $T(y+z)=(x-2y)(y+z)$ and $T(xz+y^2)=-(x-2y)(xz+y^2)$. Therefore $d_1=2$. By Theorem~\ref{thm:dPW}, $\mC$ is nearly free with $\mdr(f)=d_{1}=2$, and the module $\Syz(J_f)$ is minimally generated by three syzygies of degree two. Let us write $T=(0,Q,R)$. Since $Q+R=(x-2y)(y+z)$ and neither factor divides $Q$, we have $\gcd(Q,R)=1$. Moreover, we have $x\nmid zQ-yR$, and thus $\omega_T$ has no common factor. Finally, the locus of syzygies with finite eigenscheme is nonempty and open by upper semicontinuity of the fiber dimension in the projective family of eigenschemes.

A general element $\rho$ of the three-dimensional space $\Syz(J_f)_2$ has finite eigenscheme, and the induced foliation has degree $D=2$, leaves $\mC$ invariant, and we have $\mu(\F_{\rho})=7$ and $\tau(\F_{\rho},\mC)=6=(D+2)d-d^{2}+\tau(\mC)$. However, this is not true for every minimal generator. For instance,
\[
  \begin{aligned}
  \rho&=(3xy+4xz)\partial_x-y^{2}\partial_y-(5yz+4z^{2})\partial_z\\
      &=4(y+z)\,X'-y\,E,\qquad
  X'=x\,\partial_{x}-z\,\partial_{z},
  \end{aligned}
\]
is a Jacobian syzygy since $X'(f)=yf/(y+z)$. It belongs to a minimal system of generators, and we have $\omega_{\rho}=4\,(y+z)\bigl(yz\,dx-2xz\,dy+xy\,dz\bigr)$, up to sign. Thus $h=y+z$ is a nonconstant divisor of $f$ and $\deg\F_{\rho}=1$.  The foliation $\F_{\rho}$ is the linear foliation defined by $X'$. It leaves the line $x=0$ and the conic invariant, since $X'(x)=x$ and $X'(xz+y^2)=0$, but it does not leave the line $y+z=0$ invariant, since $X'(y+z)=-z\notin(y+z)$. Therefore $\mC$ is not $\F_{\rho}$-invariant. In fact, $\F_\rho$ is the linear foliation of Example~\ref{ex:residual-both}, and the largest $\F_\rho$-invariant subcurve of $\mC$ is the free cubic $\mC'=\{x(xz+y^{2})=0\}$, which has exponents $(1,1)$ and $\tau(\mC')=3$. Note that \eqref{eq:global-tau} does not apply to the pair $(\F_{\rho},\mC)$. Indeed, its right-hand side is equal to $2$, while the length of $Z_{\F_{\rho}}\cap\mC$ is $3$, which is the value that the formula gives for $\mC'$, since $(1+2)\cdot3-3^{2}+3=3$.  Note also that, by the first assertion of Lemma~\ref{lem:syz}, the curve $\mC$ cannot be $\F_{\rho}$-invariant, since $\mdr(f)=2>1=\deg\F_{\rho}$.
\end{example}

\section{Global Tjurina numbers and residual singular schemes}\label{sec:tau}
In this section we prove Theorem~\ref{thm:residual} and Theorem~\ref{thm:residual-scheme}. We start with the relation between the global Tjurina number of a foliation along an invariant curve and the global Tjurina number of the curve, which will be used in all the numerical results below.
The identity in Proposition~\ref{prop:global-tau} is due to Esteves and Kleiman. It is equation (3.3.1) in \cite{EK-plane}, where it is proved for a foliation of minimal degree leaving $\mC$ invariant and is used to bound $\tau(\mC)$ in terms of this minimum (see \cite[Proposition 3.3]{EK-plane}). For any foliation leaving $\mC$ invariant, it follows from \cite[Proposition 5.2]{EK-one}, since for a plane curve the invariant $\lambda(\mC)$ considered there is $\tau(\mC)$. For the convenience of the reader, we include a short proof which uses the local identity \eqref{eq:tauGSV} and the global formula \eqref{eq:sumGSV} for the GSV-index.

\begin{proposition}\label{prop:global-tau}
Let $\F$ be a foliation of degree $D$ on $\PP$ leaving a reduced algebraic curve $\mC$ of degree $d$ invariant. Then
\begin{equation}\label{eq:global-tau}
\tau(\F,\mC)=(D+2)d-d^2+\tau(\mC).
\end{equation}
\end{proposition}
\begin{proof}
At a regular point of the foliation a reduced invariant curve germ is the unique local leaf through the point and is therefore smooth. Since every singular point of the invariant curve is a singular point of the foliation, we can sum \eqref{eq:tauGSV} over $\Sing(\F)\cap\mC$. The Tjurina numbers of the curve vanish at its smooth points, thus their sum is $\tau(\mC)$, and the sum of the GSV-indices is $(D+2)d-d^2$ by \eqref{eq:sumGSV}.
\end{proof}

\begin{example}\label{ex:global-tau}
Let $\mC=V(xyz)$ and $X=x\partial_x-y\partial_y$. The coefficients of $\omega_X$ are \[
 -yz,\qquad -xz,\qquad 2xy,
\] which have no common factor. Thus $D=1$ and, since $d=3$ and $\tau(\mC)=3$, by \eqref{eq:global-tau} we have $\tau(\F,\mC)=3$. Indeed, the singular scheme of $\F$ consists of the three vertices of the triangle, with the reduced structure, and each of them contributes one to $\tau(\F,\mC)$.
\end{example}

\subsection{Bounds and numerical characterizations}
Now we will use \eqref{eq:global-tau} to write the numerical criteria of Section~\ref{sec:prelim} in terms of the Tjurina number of a foliation along the curve.

Recall that, by the bounds of du Plessis and Wall for the Tjurina number of a curve, we have
\[
(d-1)(d - d_1 - 1) \le \tau(\mC) \le (d-1)(d - d_1 - 1) + d_1^2,
\]
where \(d_1 = \mdr(\mC)\) is the minimal degree of a syzygy of \(\mC\). Using these bounds in \eqref{eq:global-tau} we have
\begin{align*}
\tau(\F, \mC)&\ge (d-1)(d - d_1 - 1) + (D+2)d - d^2,\\ \tau(\F, \mC)&\le (d-1)(d - d_1 - 1) + d_1^2 + (D+2)d - d^2.
\end{align*}

Simplifying the left-hand side:
\[
(d-1)(d - d_1 - 1) + (D+2)d - d^2  = d(D - d_1) + d_1 + 1.
\]
For the right-hand side:
\[
(d-1)(d - d_1 - 1) + d_1^2 + (D+2)d - d^2  = d(D - d_1) + d_1^2 + d_1 + 1.
\]
Thus we obtain the bounds
\begin{corollary}\label{bound_tiju} Let \(\F\) be a holomorphic foliation on \(\mathbb{CP}^2\) of degree $D$ and let \(\mC\) be a reduced $\F$-invariant algebraic curve of degree $d$. Then
\begin{equation}\label{eq:tauformula}
    d(D - d_1) + d_1 + 1 \le \tau(\F, \mC) \le d(D - d_1) + d_1^2 + d_1 + 1,
\end{equation}
where \(d_1 = \mdr(\mC)\) is the minimal degree of a Jacobian syzygy of \(\mC\).
\end{corollary}

Note that the difference between $\tau(\F,\mC)$ and the lower bound is
\begin{equation}\label{eq:difference}
\tau(\F,\mC)-\bigl(d(D-d_1)+d_1+1\bigr)=\tau(\mC)-(d-1)(d-d_1-1).
\end{equation}
By Lemma~\ref{lem:syz} we have $d_1\le D$ whenever $\mC$ is $\F$-invariant, so that the lower bound in Corollary~\ref{bound_tiju} is at least $d_1+1$.

Are these bounds for $\tau(\F, \mC)$ sharp?

\begin{example}\label{ex:sharp-bounds}
The answer is affirmative for both bounds. For the upper bound, let
\[
h=(x+y)(x-y)(x+2y),\qquad f=zh,
\]
and consider the syzygy $X=h_y\partial_x-h_x\partial_y$. The curve $\mC=V(f)$ has degree $d=4$ and its singularities are one ordinary triple point and three nodes, and therefore $\tau(\mC)=7$. Since $x\partial_x+y\partial_y-3z\partial_z$ is a linear syzygy and the curve is not a cone, we have $d_1=1$. The coefficients of $\omega_X$ are $-zh_x,-zh_y,3h$, and they have no common factor. Thus $D=2$ and we have
\[
\tau(\F,\mC)=7=4(2-1)+1^2+1+1.
\]
For the lower bound, we consider $f=y(xz+y^2)$ and $X=x\partial_x-z\partial_z$. In this case we have $d=3$, $d_1=D=1$ and $\tau(\mC)=2$, thus
\[
\tau(\F,\mC)=2=3(1-1)+1+1.
\]
\end{example}

From Theorem~\ref{thm:dPW} we also get the following characterizations of free and nearly free curves.

\begin{corollary}\label{prop1}
Let $\F$ be a foliation of degree $D$ leaving a reduced curve $\mC$ of degree $d$ invariant, and set $d_1=\mdr(f)>0$. Then $\mC$ is free if and only if
\[
\tau(\F,\mC)=d(D-d_1)+d_1^2+d_1+1.
\]
If $d_1\le d/2$, then $\mC$ is nearly free if and only if
\[
\tau(\F,\mC)=d(D-d_1)+d_1^2+d_1.
\]
\end{corollary}
\begin{proof}
By \eqref{eq:global-tau}, the two equalities are equivalent to the equalities of Theorem~\ref{thm:dPW} which characterize free and nearly free curves.
\end{proof}

\begin{example}\label{ex:criteria-relative}
For $\mC=V(xyz)$ and the foliation of degree one of Example~\ref{ex:global-tau}, the equality is $3=1^2+1+1$, as expected since the triangle is free. For $\mC=V(y(xz+y^2))$ and $X=x\partial_x-z\partial_z$, the equality is $2=1^2+1$, as expected since this curve is nearly free. In both cases $D=d_1=1$.

For comparison, let $h=xy(x-y)$, $f=zh$ and $\mC=V(f)$. This is the case $d=4$ of the example in \cite[Remark 3.4]{EK-plane}, which consists of $d$ lines, $d-1$ of them concurrent. The curve has one ordinary triple point and three nodes. By the syzygy $V=x\partial_x+y\partial_y-3z\partial_z$ we have $d_1=1$, since the four lines are not concurrent. Thus $\tau(\mC)=7$ and $\mC$ is free with exponents $(1,2)$. But
\[
 \omega_V=4z(y\,\mathrm{d}x-x\,\mathrm{d}y).
\]
As $V$ spans $\Syz(J_f)_1$, no degree-one foliation leaves the whole curve invariant. In degree two the field $W=h_y\partial_x-h_x\partial_y$ has finite eigenscheme and preserves $\mC$. Here the minimal foliation degree is $2$, whereas $\mdr(f)=1$.

\end{example}
Corollaries~\ref{bound_tiju} and~\ref{prop1} follow at once from Proposition~\ref{prop:global-tau} and Theorem~\ref{thm:dPW}, that is, from the identity of Esteves and Kleiman, the bounds of du Plessis and Wall \cite{dPW} and the characterizations of free and nearly free curves by Dimca \cite{D}. If $D=d_1$, the upper bound in \eqref{eq:tauformula} reads $\tau(\F,\mC)\le d_1^2+d_1+1=\mu(\F)$, that is, $\deg(Z_\F\cap\mC)\le\deg Z_\F$. Esteves and Kleiman use this argument with the least degree of a foliation having $\mC$ as a leaf. As we can see in Example~\ref{ex:criteria-relative}, this degree can be strictly larger than $d_1$. See \cite[Proposition 3.3 and Remark 3.4]{EK-plane}.

Esteves and Kleiman also improved the lower bound of du Plessis and Wall. Let $u$ be the number of singular points of $\mC$ which are not quasi-homogeneous. If $\mC$ is invariant by a foliation of degree $D$, then $\tau(\mC)\ge(d-1)(d-D-1)+u$ \cite[Theorem 3.2]{EK-plane}. By \eqref{eq:global-tau}, this is equivalent to
\[
\tau(\F,\mC)\ge D+1+u.
\]
For $D=d_1$ it improves the lower bound in \eqref{eq:tauformula} by $u$, and it gives $u\le\tau(\mC)-(d-1)(d-d_1-1)$. For instance, let $\mC$ be the P\l oski quintic $f=x\,q\,(q+x^2)$ with $q=y^2-2xz$ of Example~\ref{ex:nonQH}, and let $\F$ be the foliation of degree one defined by $x\partial_y+y\partial_z$. Then $\tau(\mC)=13$ and $u=1$, and $\tau(\F,\mC)=3=D+1+u$, while the lower bound in \eqref{eq:tauformula} is $2$.

\subsection{Residual length and the Bourbaki degree}

Now we will measure the part of the singular scheme that remains after
its scheme-theoretic intersection with the curve. Note that it includes
local contributions at points on the curve, even when the entire
support of the singular scheme lies there.

\begin{theorem}\label{thm:residual}
Let $\F$ be a foliation of degree $D$ leaving a reduced curve
$\mC$ of degree $d$ invariant. Put $d_1=\mdr(f)>0$. Then
\begin{equation}\label{eq:residual}
\mu(\F)-\tau(\F,\mC)
=\Bour(\mC)+(D-d_1)(D+d_1+1-d).
\end{equation}
If $D=d_1$, this becomes
\begin{equation}\label{eq:residual-min}
\mu(\F)-\tau(\F,\mC)=\Bour(\mC).
\end{equation}
In this case, $\mC$ is free exactly when
$Z_{\F}\subset\mC$ as schemes, and it is nearly free exactly
when the complementary length is one.
\end{theorem}

\begin{proof}
By \eqref{eq:global-tau} and \eqref{eq:milnor} we have
\[
\mu(\F)-\tau(\F,\mC)
=D^2+D+1-(D+2)d+d^2-\tau(\mC).
\]
If we subtract \eqref{eq:bour-formula} from this equality, the right-hand side becomes
\[
D^2+D-Dd-d_1^2-d_1+dd_1
=(D-d_1)(D+d_1+1-d),
\]
and therefore we obtain \eqref{eq:residual}.
Now let us assume that $D=d_1$. Recall that $\Bour(\mC)=0$ if and only if $\mC$ is free, by \eqref{eq:bour-formula} and Theorem~\ref{thm:dPW}, and that $\Bour(\mC)=1$ if and only if $\mC$ is nearly free, see \cite[Proposition 2.18]{JNS}.

Now we will prove that $\mu(\F)-\tau(\F,\mC)=0$ if and only if $Z_{\F}\subset\mC$. By \eqref{eq:tauleqmu}, at every point $p$ of $\Sing(\F)\cap\mC$ the difference $\mu_p(\F)-\tau_p(\F,\mC)$ is nonnegative, and it is zero if and only if the local equation of $\mC$ belongs to the ideal of $Z_{\F}$ at $p$. Moreover, each singular point of $\F$ outside $\mC$ contributes with its Milnor number. Therefore $\mu(\F)-\tau(\F,\mC)=0$ if and only if $Z_{\F}\subset\mC$.
\end{proof}

Note that Theorem~\ref{thm:residual} is a consequence of the identity of Esteves and Kleiman (see Proposition~\ref{prop:global-tau}) and of the formula \eqref{eq:bour-formula} for the Bourbaki degree. We will see below that $\mu(\F)-\tau(\F,\mC)=c_2(\mathcal E(D))$ and $\Bour(\mC)=c_2(\mathcal E(d_1))$, where $\mathcal E$ is the bundle whose Chern classes are given in \eqref{eq:chern-E}. Thus \eqref{eq:residual} says that $c_2(\mathcal E(D))-c_2(\mathcal E(d_1))=(D-d_1)(D+d_1+1-d)$.

\begin{example}\label{ex:residual-both}
First we consider a foliation of minimal degree. Let
$f=y(xz+y^2)$ and $X=x\partial_x-z\partial_z$.
The coefficients of $\omega_X$ are $yz,-2xz,xy$, which have no common factor, thus $D=d_1=1$.
The singular scheme consists of the three coordinate points, with the reduced structure. The curve contains $[1:0:0]$ and
$[0:0:1]$, while $[0:1:0]$ is not on the curve. Thus we have
\[
\mu(\F)-\tau(\F,\mC)
=3-2=1=\Bour(\mC).
\]

Now let us consider a foliation whose degree is not minimal. Let $f=xyz$ and
\[
X=x(x+y)\partial_x-xy\partial_y-yz\partial_z.
\]
Here we have $X(f)=0$, and the coefficients of $\omega_X$ are
\[
yz(y-x),\qquad -xz(x+2y),\qquad xy(2x+y).
\]
They have no common factor, and therefore $D=2$, while $d_1=1$.
Since $d=3$, $\tau(\mC)=3$ and $\Bour(\mC)=0$, we obtain
\[
\mu(\F)-\tau(\F,\mC)
=7-6=1
=(2-1)(2+1+1-3).
\]
The support of the singular scheme is contained in the triangle. However, at $[0:0:1]$ the ideal of the singular scheme in the affine chart $z=1$ is
\[
I=(x^2+2xy,\,y^2-xy).
\]
The quotient by $I$ has basis $1,x,y,xy$, while the quotient by $I+(xy)$ has basis $1,x,y$, and the local residual contribution is one. Therefore $Z_{\F}$ is not contained in $\mC$ as a scheme, although its support is contained in $\mC$.
\end{example}

\begin{remark}\label{rem:residual-ideal}
The residual scheme is defined by the ideal sheaf quotient
$\mathcal I_{Z_{\F}}:\mathcal I_{\mC}$.
Locally, let $I=\mathcal I_{Z_{\F},p}$ and let $f$
be a reduced local equation of $\mC$.
By multiplication by $f$ we have the exact sequence
\[
0\longrightarrow \mathcal O_p/(I:f)
\overset{\cdot f}{\longrightarrow}\mathcal O_p/I
\longrightarrow\mathcal O_p/(I,f)
\longrightarrow0.
\]
Consequently, the length of the residual scheme
$\operatorname{Res}_{\mC}(Z_\F)$ is
$\mu(\F)-\tau(\F,\mC)$. Globally, if $X$ is a syzygy with finite eigenscheme inducing $\F$, the residual scheme is defined by the homogeneous ideal quotient $I_X:(f)$, which is the eigenscheme ideal quotient considered by Dimca and Sticlaru \cite{DS-eigen}. Indeed, $I_X$ is saturated, and therefore so is $I_X:(f)$. If $\mathfrak m^k Hf\subset I_X$ for $\mathfrak m=(x,y,z)$, then $Hf\in I_X$.
Equation~\eqref{eq:residual-min} is an equality of lengths. In Theorem~\ref{thm:residual-scheme} below we will see that it, and more generally \eqref{eq:residual}, comes from an equality of schemes, which we prove by showing the equality of the homogeneous ideals before saturation. For $D=d_1$ and $2d_1\le d-1$, the identification of $I_X:(f)$ with the Bourbaki ideal is \cite[Remark 5.1]{DS-eigen}.
\end{remark}

\subsection{The residual scheme as a zero scheme}
Now we will describe the residual scheme of Remark~\ref{rem:residual-ideal} as the zero scheme of a section of a vector bundle. Let $\mathcal E$ be the coherent sheaf on $\PP$ associated with the graded module $\Syz(J_f)$. Since $\Syz(J_f)$ is the kernel of the graded map $S^3\to S(d-1)$ given by the partial derivatives, thus a second syzygy of $S/J_f$ up to a shift, it is a reflexive module of rank two. Therefore $\mathcal E$ is a vector bundle of rank two on $\PP$ and we have $\Syz(J_f)=\bigoplus_t H^0(\PP,\mathcal E(t))$. Recall that $\mathcal E(1)$ is the bundle of logarithmic vector fields along $\mC$ (see \cite{DS-jumping,DSe}). The Chern classes of $\mathcal E$ are
\begin{equation}\label{eq:chern-E}
c_1(\mathcal E)=1-d,\qquad c_2(\mathcal E)=(d-1)^2-\tau(\mC).
\end{equation}
Indeed, in order to compute $c_1$ we use the sequence $0\to\mathcal E\to\mathcal O_{\PP}^3\to\mathcal I_{\Sigma_f}(d-1)\to 0$. For $c_2$, if we sheafify \eqref{eq:bour-sequence} we have $c_2(\mathcal E)=d_1(d-1-d_1)+\Bour(\mC)$, and this is equal to $(d-1)^2-\tau(\mC)$ by \eqref{eq:bour-formula}.

We denote $\nabla f=(\partial_0f,\partial_1f,\partial_2f)$ and we identify vector fields with vectors in $S^3$. In what follows, $\times$ and $\cdot$ are the cross product and the dot product on $S^3$.

\begin{lemma}\label{lem:phi}
Let $X\in\Syz(J_f)_D$ and assume that the coefficients of $X$ have no common factor. For every homogeneous $\rho\in\Syz(J_f)$ there is a unique homogeneous $\varphi_X(\rho)\in S$ such that
\[
X\times\rho=\varphi_X(\rho)\,\nabla f .
\]
The map $\varphi_X\colon\Syz(J_f)\to S(D+1-d)$ is $S$-linear with kernel $S\,X$. Moreover,
\begin{equation}\label{eq:key-identity}
d\,\varphi_X(\rho)\,f=(E\times X)\cdot\rho ,
\end{equation}
and the coordinates of $E\times X$ are, up to sign, the generators $yR-zQ,\ zP-xR,\ xQ-yP$ of the eigenscheme ideal $I_X$.
\end{lemma}
\begin{proof}
Let $K$ be the fraction field of $S$. The vectors of $K^3$ which are orthogonal to $\nabla f$ with respect to the dot product form a plane $\Pi$. If $X$ and $\rho$ are linearly independent over $K$, then they span $\Pi$ and, since $X\times\rho$ is orthogonal to both of them, it is a multiple of $\nabla f$. If they are linearly dependent, then $X\times\rho=0$. In both cases we have $X\times\rho=\varphi\nabla f$ for some $\varphi\in K$. Now, since $f$ is reduced, the partial derivatives of $f$ have no common factor. Indeed, by Euler's formula such a factor would divide $f$, and then $\mC$ would be singular along one of its components. Thus $\varphi\in S$. This divisibility does not require primitivity. If nonzero, $\varphi$ is homogeneous of degree $D+\deg\rho-(d-1)$. It is clear that $\varphi_X$ is $S$-linear. If $\varphi_X(\rho)=0$, then $\rho=a X$ with $a\in K$, and we have $a\in S$ because the coefficients of $X$ have no common factor. Finally, we have
\begin{align*}
d\,\varphi_X(\rho) f&=\varphi_X(\rho)\,\nabla f\cdot E=(X\times\rho)\cdot E\\
&=\det(X,\rho,E)=\det(E,X,\rho)=(E\times X)\cdot\rho,
\end{align*}
and $E\times X=(yR-zQ,\ zP-xR,\ xQ-yP)$.
\end{proof}

We denote by $\Phi_X\subset S$ the image of $\varphi_X$, shifted in order to be an ideal of $S$. By Lemma~\ref{lem:phi} we have an exact sequence
\begin{equation}\label{eq:bour-type}
0\longrightarrow S(-D)\overset{X}{\longrightarrow}\Syz(J_f)\overset{\varphi_X}{\longrightarrow}\Phi_X(D+1-d)\longrightarrow0,
\end{equation}
which, for $X=\rho_1$ of degree $d_1$, is the Bourbaki sequence \eqref{eq:bour-sequence}, and so $\Phi_{\rho_1}=B_{\rho_1}$. Let $W_X\subset\PP$ be the subscheme defined by $\Phi_X$.

\begin{theorem}\label{thm:residual-scheme}
Let $\mC=V(f)\subset\PP$ be a reduced curve of degree $d$ and let $X\in\Syz(J_f)_D$ be a syzygy whose eigenscheme $\Gamma_X$ is finite. Let $\F$ be the foliation of degree $D$ induced by $X$, so that $Z_\F=\Gamma_X$ and $\mC$ is $\F$-invariant. Then:
\begin{enumerate}
\item[(i)] $W_X$ is the zero scheme of the section of $\mathcal E(D)$ defined by $X$. It is empty or a zero-dimensional local complete intersection and has length
\[
\operatorname{length}(W_X)=c_2(\mathcal E(D))=(d-1)^2-D(d-1-D)-\tau(\mC).
\]
\item[(ii)] The following equality holds in $S$ before saturation,
\[
 I_X:(f)=\Phi_X .
\]
Consequently, as subschemes of $\PP$,
\[
\operatorname{Res}_{\mC}(Z_\F)=W_X .
\]
In particular, $\Phi_X$ is saturated by Remark~\ref{rem:residual-ideal}.
\end{enumerate}
In particular, if $D=d_1$, the residual scheme $\operatorname{Res}_{\mC}(Z_\F)$ is the Bourbaki scheme $W_X=V(\Phi_X)$ of $\mC$ defined by the syzygy $X$ of minimal degree. In this case $I_X:(f)=B_X$, where $I_X$ is the ideal of the eigenscheme and $B_X$ is the Bourbaki ideal of $X$.
\end{theorem}

Note that, for $D=d_1$, part (i) of Theorem~\ref{thm:residual-scheme} was proved by Dimca and Sticlaru in \cite[Theorem 5.1 and Remark 5.2]{DS-jumping}. For part (ii), compare the determinant argument of \cite[Theorem 2.5]{DIMSV23} and \cite[Section 5 and Remark 5.1]{DS-eigen}.

\begin{proof}
Since $\Gamma_X$ is finite, the coefficients of $\omega_X$ have no common factor. Then the coefficients of $X$ have no common factor either, because a common factor of $P,Q,R$ divides every coefficient of $\omega_X$. Thus we can apply Lemma~\ref{lem:phi}.

(i) Let $s_X\in H^0(\PP,\mathcal E(D))$ be the section defined by $X$. By Euler's formula, the gradient $\nabla f$ does not vanish outside the finite set $\Sing(\mC)$. Thus outside $\Sing(\mC)$, the sheaf $\mathcal E$ is the kernel of the surjection $\mathcal O_{\PP}^3\to\mathcal O_{\PP}(d-1)$ given by $\nabla f$, and it is a subbundle of $\mathcal O_{\PP}^3$. It follows that, outside $\Sing(\mC)$, the section $s_X$ vanishes at a point $q$ if and only if $P(q)=Q(q)=R(q)=0$. Since these points belong to $\Gamma_X$, which is finite, the zero scheme $Z(s_X)$ is finite. At each zero the two local coefficients of $s_X$ form a regular sequence in the regular local ring of the surface. Then from the Koszul complex of $s_X$ we obtain the exact sequence
\[
0\longrightarrow\mathcal O_{\PP}\overset{s_X}{\longrightarrow}\mathcal E(D)\overset{s_X\wedge\,\cdot\,}{\longrightarrow}\mathcal I_{Z(s_X)}\otimes\det(\mathcal E(D))\longrightarrow0,
\]
and so $\operatorname{length}Z(s_X)=c_2(\mathcal E(D))$. Now consider the map $\Lambda^2\mathcal E\to\Lambda^2\mathcal O^3_{\PP}\cong\mathcal O^3_{\PP}$ given by $\rho\wedge\rho'\mapsto\rho\times\rho'$. By the divisibility argument in Lemma~\ref{lem:phi}, this map factors through $\mathcal O_{\PP}(1-d)\cdot\nabla f\cong\mathcal O_{\PP}(1-d)$, and the induced map $\Lambda^2\mathcal E\to\mathcal O_{\PP}(1-d)$ is a nonzero morphism between line bundles of the same degree, and it is an isomorphism. With the identification $\det\mathcal E\cong\mathcal O_{\PP}(1-d)$ obtained in this way, the map $s_X\wedge\,\cdot\,$ is the sheafification of $\varphi_X$ twisted by $D$, with target contained in $\det(\mathcal E(D))\simeq\mathcal O_{\PP}(2D+1-d)$. Therefore the ideal sheaf of $Z(s_X)$ is the sheafification of $\Phi_X$, that is, $Z(s_X)=W_X$. Finally,
\[
c_2(\mathcal E(D))=c_2(\mathcal E)+D\,c_1(\mathcal E)+D^2=(d-1)^2-\tau(\mC)+D(1-d)+D^2,
\]
by \eqref{eq:chern-E}.

(ii) By \eqref{eq:key-identity} we have $d\,\varphi_X(\rho)\,f\in I_X$ for every $\rho\in\Syz(J_f)$. Thus $\Phi_X\subseteq I_X:(f)$, which means that $\operatorname{Res}_{\mC}(Z_\F)\subseteq W_X$ as schemes.

For the reverse inclusion, let us take a nonzero homogeneous $H\in I_X:(f)$. Since the coordinates of $E\times X$ generate $I_X$, we can write
\[
                d\,H f=\det(E,X,Y)
\]
for a homogeneous vector field $Y$ of degree $\deg H+d-D-1$.
Let $q$ be an irreducible factor of $f$ and work over $\operatorname{Frac}(S/(q))$. The images of $E$ and $X$ are independent, since otherwise $q$ would divide all the minors of $(E\mid X)$. The determinant vanishes modulo $q$, thus $Y$ belongs to their span over this field. Since $E(f)=d\,f$ and $X(f)=0$, it follows that $q\mid Y(f)$. The same holds for every factor of the reduced polynomial $f$. Thus $Y(f)=A f$ for some $A\in S$.
We set $\rho=Y-(A/d)E$. Then $\rho\in\Syz(J_f)$ and
\[
          d\,f\varphi_X(\rho)=\det(E,X,\rho)=d\,H f .
\]
Thus $H=\varphi_X(\rho)$. The two homogeneous ideals coincide, which proves the scheme identity.

Alternatively, the equality of schemes follows from the inclusion above by comparing lengths. Indeed, by Remark~\ref{rem:residual-ideal} and Theorem~\ref{thm:residual} we have
\[
\operatorname{length}\operatorname{Res}_{\mC}(Z_\F)=\mu(\F)-\tau(\F,\mC)=\Bour(\mC)+(D-d_1)(D+d_1+1-d).
\]
By \eqref{eq:bour-formula}, the right-hand side is equal to $(d-1)^2-D(d-1-D)-\tau(\mC)$, which is the length of $W_X$ by (i). Since a closed immersion of finite schemes of the same length is an isomorphism, we have that $\operatorname{Res}_{\mC}(Z_\F)=W_X$. Finally, if $D=d_1$, then \eqref{eq:bour-type} is the Bourbaki sequence and $W_X$ is the Bourbaki scheme.
\end{proof}

\begin{remark}
By Theorem~\ref{thm:residual-scheme}, the complementary length in \eqref{eq:residual} is the second Chern class of $\mathcal E(D)$. In particular, it does not depend on $d_1$, although $d_1$ appears in \eqref{eq:residual} through $\Bour(\mC)$. The residual scheme itself may depend on the chosen syzygy. For instance, in the first part of Example~\ref{ex:residual-both} the residual scheme is the reduced point $[0:1:0]$, which is the Bourbaki scheme of the nearly free cubic $V(y(xz+y^2))$. In the second case the residual scheme is the reduced point $[0:0:1]$ on the triangle. In fact, locally we have $I:(xy)=(x,y)$ by the displayed basis of the quotient. Both residual schemes have length one. To see the dependence on $X$ with the curve and degree fixed, we can interchange $y$ and $z$ in the second example, permuting both the coordinates and the corresponding vector field components. The triangle is unchanged and the residual point moves from $[0:0:1]$ to $[0:1:0]$.
\end{remark}

\begin{remark}\label{rem:local-proof}
The scheme identity in part (ii) of Theorem~\ref{thm:residual-scheme} also has a local proof, which does not use lengths. Let $p\in\Sing(\F)\cap\mC$, let $g$ be a reduced local equation of $\mC$ at $p$ and let $\delta_1,\delta_2$ be a basis of the $\mathcal O_p$-module of logarithmic vector fields along $\mC$ at $p$ (see \cite{Saito1} and \cite[Section 2]{CFH}). By Saito's criterion we have $\det(\delta_1,\delta_2)=u\,g$ with $u$ a unit. Near $p\in\operatorname{Sing}(\F)$, the foliation $\F$ is defined by a vector field $v=P\partial_x+Q\partial_y$ tangent to $\mC$, and therefore $v=a\,\delta_1+b\,\delta_2$ with $a,b\in\mathcal O_p$. That is, $(P,Q)^t=A\,(a,b)^t$, where the columns of $A$ are the coefficients of $\delta_1$ and $\delta_2$. The ideal $(P,Q)$ defines $Z_\F$ near $p$. Since $\mathcal E(1)$ is the bundle of logarithmic vector fields along $\mC$ and $s_X$ corresponds to $v$ after trivializing $\mathcal O_{\PP}(D-1)$, the ideal $(a,b)$ defines $W_X$ near $p$. Since $Z_\F$ is finite, $P,Q$ is a regular sequence, and by \cite[Proposition 1.2, formula (2)]{SS} applied with the transpose matrix in the row convention we have $(P,Q):\bigl((P,Q)+(\det A)\bigr)=(a,b)$, that is, $(P,Q):(\det A)=(a,b)$. Therefore we have $(P,Q):(g)=(a,b)$. At a regular point of $\F$ on $\mC$ both ideals are the unit ideal. Away from $\mC$, $g$ is a unit and both ideals define $Z_\F$.
\end{remark}

For a syzygy $X$ of minimal degree with finite eigenscheme and $p\in\PP$, we denote by $\Bour_p(\mC,X)$ the length at $p$ of the Bourbaki scheme $W_X$, so that $\Bour(\mC)=\sum_p\Bour_p(\mC,X)$. This definition agrees with \cite[Definition 3.3, Proposition 3.4 and Remark 3.5]{ALS}, with length zero for the empty scheme. Passing to the analytic local ring preserves finite lengths.

\begin{corollary}\label{cor:local-bour}
Let $X\in\Syz(J_f)_{d_1}$ be a syzygy of minimal degree with finite eigenscheme and let $\F$ be the induced foliation. Then $\Bour_p(\mC,X)=\mu_p(\F)-\tau_p(\F,\mC)$ for $p\in\mC$, and $\Bour_p(\mC,X)=\mu_p(\F)$ for $p\notin\mC$.
\end{corollary}
\begin{proof}
By Theorem~\ref{thm:residual-scheme} we have $W_X=\operatorname{Res}_{\mC}(Z_\F)$. For $p\in\mC$, by the exact sequence in Remark~\ref{rem:residual-ideal} we have the first formula. For $p\notin\mC$, the local equation of $\mC$ is a unit, and the residual scheme coincides with $Z_\F$ near $p$.
\end{proof}

Note that in Corollary~\ref{cor:local-bour} we do not need any hypothesis on separatrices or dicriticality. Under the hypotheses of Proposition~\ref{prop:local-residual}, by \eqref{eq:corB} we obtain $\Bour_p(\mC,X)=\mu_p(\mC)-\tau_p(\mC)+\chi_p(\F)$ for every $p\in\Sing(\F)\cap\mC$.

In the case of free curves we can describe the residual scheme of Theorem~\ref{thm:residual-scheme} explicitly. Let $\mC$ be a free curve and let $\{\rho_1,\rho_2\}$ be a basis of $\Syz(J_f)$ with $\deg\rho_i=d_i$. Since $d_1+d_2=d-1$, by Lemma~\ref{lem:phi} we have $\rho_1\times\rho_2=c\,\nabla f$ for some $c\in\C^*$. Now let $X=a\rho_1+b\rho_2$, where $a\in S_{D-d_1}$ and $b\in S_{D-d_2}$, and assume that $\Gamma_X$ is finite. Then we have $\varphi_X(\rho_1)=-cb$ and $\varphi_X(\rho_2)=ca$, thus $\Phi_X=(a,b)$. Therefore, $\operatorname{Res}_{\mC}(Z_{\mathcal F})=V(a,b)$.
The scheme $V(a,b)$ is either empty or a zero-dimensional complete
intersection, and its length is $(D-d_1)(D-d_2)$. For $D=d_1$ or $D=d_2$ it is empty. For $D>d_2$ both degrees are positive, and $a,b$ have no common factor since $\Gamma_X$ is finite.

The complementary length is nonnegative, thus Theorem~\ref{thm:residual} restricts the possible degrees of invariant foliations.

Let $\mC$ be a reduced curve with exponents $d_1<d_2\le\cdots\le d_m$ and let $D$ be an integer with $d_1<D<d_2$. Then we have $\Syz(J_f)_D=S_{D-d_1}\,\rho_1$. If $X=h\rho_1$ with $h\in S_{D-d_1}$, then $\omega_X=h\,\omega_{\rho_1}$, and therefore the coefficients of $\omega_X$ have the common factor $h$. By Lemma~\ref{lem:syz}, no foliation of degree $D$ leaves $\mC$ invariant. For $D\ge d_2$, by \eqref{eq:residual} we have no further restriction. Indeed, since $\mu(\F)-\tau(\F,\mC)\ge0$ we have $\Bour(\mC)\ge(D-d_1)(d-1-D-d_1)$, and since $d_1+d_2\ge d-1$, see \cite[Theorems 2.3 and 2.4]{DS6}, the right-hand side is not positive for $D\ge d_2$.

\begin{corollary}\label{cor:gaps}
Let $\mC=V(f)$ be a reduced curve of degree $d$ with first two exponents $1\le d_1\le d_2$, and let $\F$ be a foliation of degree $D$ leaving $\mC$ invariant. Then $D\ge d_1$ and
\[
\Bour(\mC)\ge (D-d_1)(d-1-D-d_1).
\]
In fact $D=d_1$ or $D\ge d_2$. If $d_1<d_2$, the degree $d_1$ occurs if and only if the unique minimal syzygy up to scalar has finite eigenscheme. If $\mC$ is free, every degree $D\ge d_2$ occurs.
\end{corollary}
\begin{proof}
By Lemma~\ref{lem:syz}(i) we have $D\ge d_1$. Since $\mu(\F)-\tau(\F,\mC)\ge0$, the inequality for $\Bour(\mC)$ follows from \eqref{eq:residual}. By the argument preceding the corollary we can exclude all intermediate degrees, including for nearly free curves. If $d_1<d_2$, then $\Syz(J_f)_{d_1}=\C\rho_1$, and the assertion about $d_1$ follows from Lemma~\ref{lem:syz}.

Suppose now that $\mC$ is free. Let us fix $D\ge d_2$ and use the basis above. Let $m=D-d_1$ and $n=D-d_2$. Relatively prime pairs form a nonempty open subset of $S_m\oplus S_n$. Indeed, the pair $(x^m,y^n)$ is relatively prime, and the complementary locus is defined by the condition $\dim V(a,b)\ge1$, which is closed by upper semicontinuity for the projective family of common zero schemes. For such a pair we set $X=a\rho_1+b\rho_2$. If an irreducible polynomial $q$ divides every coefficient of $\omega_X$, then it divides both $\det(E,X,\rho_1)$ and $\det(E,X,\rho_2)$, thus both $bf$ and $af$. Thus we have $q\mid f$.

Let us fix an irreducible factor $q$ of $f$. The condition $\omega_X\equiv0\bmod q$ is linear in the pair $(a,b)$ and defines a proper subspace. Indeed, if it held for all pairs, choosing coefficients not divisible by $q$ one at a time would give $\omega_{\rho_1}\equiv\omega_{\rho_2}\equiv0\bmod q$. By Lemma~\ref{lem:syz}(ii), both fields would be multiples of $E$ modulo $q$, forcing $q^2\mid\det(E,\rho_1,\rho_2)$, contrary to reducedness of $f$. Avoiding these finitely many proper subspaces inside the open set of relatively prime pairs we obtain a syzygy of degree $D$ with finite eigenscheme.
\end{proof}

\subsection{Local analytic contributions}
Now we will describe the complementary length in terms of local invariants of the foliation and of the curve. In particular, when $D=d_1$, we will write the Bourbaki degree as a sum of three nonnegative terms, namely the Milnor numbers of the singularities of the foliation outside the curve, the differences $\mu_p(\mC)-\tau_p(\mC)$ and the $\chi$-numbers of the foliation.

\begin{proposition}\label{prop:local-residual}
Let $\mC=V(f)\subset\PP$ be a reduced curve of degree $d$, and let $\F$ be a foliation of degree $D$ leaving $\mC$ invariant. Put $d_1=\mdr(f)>0$. Assume that $\F$ is non-dicritical at every point of $\Sing(\F)\cap\mC$ and that $\mC$ contains all local separatrices of $\F$ at those points. Then
\begin{align}\label{eq:local-residual}
\Bour(\mC)+(D-d_1)(D+d_1+1-d)
&=\sum_{p\in\Sing(\F)\setminus\mC}\mu_p(\F)\\
&+\sum_{p\in\Sing(\mC)}\bigl[\mu_p(\mC)-\tau_p(\mC)\bigr]\notag\\
&+\sum_{p\in\Sing(\F)\cap\mC}\chi_p(\F).\notag
\end{align}
In particular, if $D=d_1$, then
\begin{equation}\label{eq:bour-local}
\begin{aligned}
\Bour(\mC)
={}&\mu(\mC)-\tau(\mC)
+\sum_{p\in\Sing(\F)\cap\mC}\chi_p(\F)\\
&+\sum_{p\in\Sing(\F)\setminus\mC}\mu_p(\F).
\end{aligned}
\end{equation}
\end{proposition}
\begin{proof}
Decomposing the total Milnor number of $\F$ into contributions from points on and outside $\mC$ we have
\begin{align*}
\mu(\F)-\tau(\F,\mC)
={}&\sum_{p\in\Sing(\F)\setminus\mC}\mu_p(\F)\\
&+\sum_{p\in\Sing(\F)\cap\mC}
\bigl[\mu_p(\F)-\tau_p(\F,\mC)\bigr].
\end{align*}
The hypotheses allow us to apply \eqref{eq:corB} at every point of $\Sing(\F)\cap\mC$. Since the local Milnor and Tjurina numbers of the curve vanish at its smooth points, we obtain
\begin{align*}
\mu(\F)-\tau(\F,\mC)
={}&\sum_{p\in\Sing(\F)\setminus\mC}\mu_p(\F)
+\mu(\mC)-\tau(\mC)\\
&+\sum_{p\in\Sing(\F)\cap\mC}\chi_p(\F).
\end{align*}
Combining this equality with Theorem~\ref{thm:residual} proves \eqref{eq:local-residual}. Setting $D=d_1$ we obtain \eqref{eq:bour-local}.
\end{proof}

By the nonnegativity of the local contributions we have bounds for the analytic defect of the curve and for its total Milnor number. The bound \eqref{eq:milnor-degree-bound} also follows from the first identity of \cite[Theorem 7.1]{FS-GB-SM1} by bounding the sum of the Milnor numbers on $\mC$ by $\mu(\F)$; note that, after substituting \eqref{eq:bour-formula}, the right-hand side of \eqref{eq:bour-defect-bound} no longer depends on $d_1$.

\begin{corollary}\label{cor:bour-milnor-bound}
Under the hypotheses of Proposition~\ref{prop:local-residual}, we have
\begin{equation}\label{eq:bour-defect-bound}
\mu(\mC)-\tau(\mC)
\le \Bour(\mC)+(D-d_1)(D+d_1+1-d).
\end{equation}
Equivalently,
\begin{equation}\label{eq:milnor-degree-bound}
\mu(\mC)\le (d-1)^2-D(d-D-1).
\end{equation}
Equality holds in either inequality if and only if every singular point of $\F$ lies on $\mC$ and $\chi_p(\F)=0$ at every point of $\Sing(\F)\cap\mC$.

In particular, if $D=d_1$, then
\begin{equation}\label{eq:minimal-defect-bound}
\mu(\mC)-\tau(\mC)\le\Bour(\mC).
\end{equation}
Thus the number of non-quasi-homogeneous singular points of $\mC$ is at most $\Bour(\mC)$ when $D=d_1$.
\end{corollary}
\begin{proof}
Since all the terms in the sums of \eqref{eq:local-residual} which involve $\mu_p(\F)$ and $\chi_p(\F)$ are nonnegative, we obtain \eqref{eq:bour-defect-bound}. By \eqref{eq:bour-formula}, the right-hand side of \eqref{eq:bour-defect-bound} is equal to
\[
(d-1)^2-D(d-D-1)-\tau(\mC),
\]
and therefore \eqref{eq:bour-defect-bound} is equivalent to \eqref{eq:milnor-degree-bound}.

Moreover, the Milnor number of $\F$ at a singular point outside $\mC$ is positive. Thus the equality holds if and only if $\F$ has no singular points outside $\mC$ and all the $\chi$-numbers along the curve are zero. Finally, we take $D=d_1$. By Saito's theorem \cite{S}, each singular point of $\mC$ which is not quasi-homogeneous contributes at least one to $\mu(\mC)-\tau(\mC)$, and the last assertion follows.
\end{proof}

In the equality case of Carnicer's bound, that is, if $d=D+2$ and $\F$ is non-dicritical along $\mC$, the assumptions on the separatrices in Proposition~\ref{prop:local-residual} are satisfied by Theorem~\ref{thm:carnicer}, and the $\chi$-numbers vanish. Thus in this case we have the following formula.

\begin{corollary}\label{cor:log}
Let $\mC=V(f)\subset\PP$ be a reduced curve of degree $d\ge3$ with $d_1=\mdr(f)>0$, and let $\F$ be a foliation of degree $D=d-2$ leaving $\mC$ invariant and non-dicritical at every point of $\Sing(\mC)$. Then
\begin{equation}\label{eq:log-defect}
\mu(\mC)-\tau(\mC)+\sum_{p\in\Sing(\F)\setminus\mC}\mu_p(\F)=\Bour(\mC)+(d_1-1)(d-2-d_1).
\end{equation}
In particular, $\mu(\mC)-\tau(\mC)\le\Bour(\mC)+(d_1-1)(d-2-d_1)$.
\end{corollary}
\begin{proof}
Since $D=d-2$, formula~\eqref{eq:sumGSV} gives
\[
\sum_{p\in\Sing(\F)\cap\mC}\gsv_p(\F,\mC)=d(D+2-d)=0.
\]
At each singular point of $\mC$ the summand is nonnegative by hypothesis and \cite[Proposition 6]{Brunella97}. At any singular point of $\F$ on the smooth locus of $\mC$ it would be strictly positive, as observed after \eqref{eq:sumGSV}. Therefore no such point exists. Since $\mC$ is invariant, we obtain $\Sing(\F)\cap\mC=\Sing(\mC)$. Thus $\F$ is non-dicritical along $\mC$.

By Theorem~\ref{thm:carnicer}(ii), $\F$ is a generalized curve at every point of $\Sing(\F)\cap\mC$ and $\mC$ contains all the local separatrices of $\F$ at these points. Thus $\chi_p(\F)=0$ by \cite[Proposition 3.1]{FS-GB-SM1}, and we can apply Proposition~\ref{prop:local-residual} with $D=d-2$. In this case we have $(D-d_1)(D+d_1+1-d)=(d-2-d_1)(d_1-1)$, and the result follows.
\end{proof}

Note that for a free curve with $d_1=1$ the right-hand side of \eqref{eq:log-defect} is zero. In the next section we will see that this gives us an alternative way of obtaining the quasi-homogeneity of the singularities of $\mC$.

\section{Free curves and dicriticality}\label{sec:free}
In this section we apply the results of Section~\ref{sec:tau} to the foliations induced by the elements of a basis of $\Syz(J_f)$, when $\mC$ is a free curve. Then we study the case in which these foliations are non-dicritical along the curve.
\begin{proposition}\label{prop:free}
Let $\mC=V(f)\subset\mathbb{CP}^2$ be a free reduced curve
of degree $d$, with exponents $1\leq d_1\leq d_2$, and let
$\{X_1,X_2\}$ be a homogeneous basis of $\Syz(J_f)$, with $\deg X_i=d_i$. Fix $i\in\{1,2\}$ and let $\F_{d_i}$ be any foliation of degree $d_i$ leaving $\mC$ invariant. In particular, one can take the foliation induced by $X_i$ if the coefficients of $\omega_{X_i}$ have no nonconstant common factor.
Then $Z_{\F_{d_i}}\subset\mC$ as schemes and
\[
\tau(\F_{d_i},\mC)
=d_i^2+d_i+1
=\mu(\F_{d_i}).
\]
\end{proposition}

\begin{proof}
Since $\mC$ is free, we have $1+d_1+d_2=d$.
Since $\F_{d_i}$ has degree $d_i$ and leaves $\mC$ invariant, \eqref{eq:global-tau} and the free-curve Tjurina equality give
\[
\tau(\F_{d_i},\mC)
=d(d_i-d_1)+d_1^2+d_1+1.
\]
For $i=1$, this is $d_1^2+d_1+1$.
For $i=2$, using $d=1+d_1+d_2$, we have
\[
d(d_2-d_1)
=(1+d_1+d_2)(d_2-d_1)
=d_2-d_1+d_2^2-d_1^2,
\]
thus $\tau(\F_{d_2},\mC)=d_2^2+d_2+1$.
Finally, $d_i^2+d_i+1=\mu(\F_{d_i})$
by \eqref{eq:milnor}, since
$\deg\F_{d_i}=d_i$. Therefore the complementary length is zero, which gives the scheme-theoretic inclusion by the exact sequence in Remark~\ref{rem:residual-ideal}.
\end{proof}

\begin{example}
Let $\mC=V(f)\subset\mathbb{CP}^2$, where
\[
f(x,y,z)=xyz.
\]
Then $\mC$ is a free curve of degree $d=3$, with
exponents $d_1=d_2=1$. Indeed, the vector fields
\[
X_1=x\frac{\partial}{\partial x}
-y\frac{\partial}{\partial y},
\qquad
X_2=x\frac{\partial}{\partial x}
-z\frac{\partial}{\partial z}
\]
are Jacobian syzygies satisfying
\[
\det
\begin{pmatrix}
x & y & z\\
x & -y & 0\\
x & 0 & -z
\end{pmatrix}
=3xyz.
\]
Thus by Saito's criterion $\{X_1,X_2\}$ is a
homogeneous basis of $\Syz(J_f)$.

However, the foliations induced by these particular
generators have dicritical singularities. Indeed,
the foliation induced by $X_1$ is dicritical at
$[1:0:0]$ and $[0:1:0]$, whereas the foliation
induced by $X_2$ is dicritical at $[1:0:0]$
and $[0:0:1]$. Indeed, in suitable local coordinates these fields are, up to a nonzero scalar, $u\partial_u+2v\partial_v$. The curves $v=c u^2$ give infinitely many separatrices.

To obtain a non-dicritical foliation, consider
\[
Y=X_2+\sqrt{2}\,X_1,
\]
that is,
\[
Y=(1+\sqrt{2})x\frac{\partial}{\partial x}
-\sqrt{2}y\frac{\partial}{\partial y}
-z\frac{\partial}{\partial z}.
\]
Since
\[
\det(E,X_1,Y)=3xyz,
\]
the pair $\{X_1,Y\}$ is also a homogeneous basis
of $\Syz(J_f)$.

The foliation $\F_Y$ induced by $Y$ has degree
one, leaves $\mC$ invariant, and has precisely
three singularities:
\[
p_1=[1:0:0],\qquad
p_2=[0:1:0],\qquad
p_3=[0:0:1].
\]
The ratios of the eigenvalues of its linear parts
at these points are, respectively,
\[
\lambda_{p_1}=-1+\frac{3\sqrt{2}}{2},
\qquad
\lambda_{p_2}=5+3\sqrt{2},
\qquad
\lambda_{p_3}=-4-3\sqrt{2}.
\]
None of these ratios belongs to $\mathbb Q_{>0}$.
Thus all singularities of $\F_Y$ are
reduced and non-dicritical. Therefore, $\mC$ and $\F_Y$ satisfy the hypotheses
of Theorem~\ref{thm:free} below. Note that the three singularities of $\mC$ are ordinary double points,
thus they are quasi-homogeneous, in accordance with this theorem.
\end{example}

\begin{remark}
In the preceding example we can see that the existence of dicritical singularities for the foliations induced by Jacobian syzygies may depend on the choice of the homogeneous basis of $\Syz(J_f)$. Indeed, when the two exponents of a free curve coincide, different linear combinations of the generators may induce foliations with different behavior. In the case of $\mC=V(xyz)$, the foliations induced by $X_1$ and $X_2$ have dicritical singularities, while the foliation induced by $Y=X_2+\sqrt{2}\,X_1$ is non-dicritical and leaves $\mC$ invariant. Therefore, the assumption of non-dicriticality in Theorem~\ref{thm:free} is an assumption on the foliation induced by the chosen syzygy, and not on the free curve.
\end{remark}

\begin{remark}
To apply Proposition~\ref{prop:free} to a prescribed basis member $X_i$, one must check that its projective form has no nonconstant common factor. Indeed, as observed in Lemma~\ref{lem:syz}, a Jacobian syzygy $X_i$ of degree $d_i$ may induce a projective $1$-form of the form
\[
\omega_{X_i}=h_i\widetilde{\omega}_i,
\]
where $h_i$ is a nonconstant homogeneous polynomial. After removing this common factor, we obtain a foliation of degree $d_i-\deg h_i$ which does not necessarily leave the whole curve $\mC$ invariant. Thus in order to have the equality
\[
\tau(\mathcal{F}_{d_i},\mC)
=
d_i^2+d_i+1
\]
we need to check that the induced foliation has degree $d_i$ and leaves $\mC$ invariant. For instance, in Example~\ref{ex:criteria-relative} the factor $z$ in $\omega_V$ lowers the degree to zero. The resulting pencil of lines through $[0:0:1]$ does not preserve $z=0$.
\end{remark}

\subsection{Non-dicritical foliations along free curves}
Now we will use Proposition~\ref{prop:free}, the global formula \eqref{eq:sumGSV} for the GSV-index and the equality case of Theorem~\ref{thm:carnicer} in order to obtain restrictions on the exponents and on the singularities of a free curve.

\begin{theorem}\label{thm:free}
Let $\mathcal C$ be a free reduced curve in $\mathbb{CP}^2$
of degree $d$, with exponents $1\leq d_1\leq d_2$.
Let $\mathcal F_{d_2}$ be a foliation of degree $d_2$ leaving $\mathcal C$ invariant. Assume that it is non-dicritical at every point of $\Sing(\mathcal C)$.
Then $d_1=1$ and all singularities of
$\mathcal C$ are quasi-homogeneous. Moreover, $\mathcal F_{d_2}$ is logarithmic and $\Sing(\mathcal F_{d_2})=\Sing(\mathcal C)$ as sets.
\end{theorem}

\begin{proof}
By \eqref{eq:sumGSV} and the equality $d=1+d_1+d_2$, we have
\[
 \sum_{p\in\Sing(\F_{d_2})\cap\mC}\gsv_p(\F_{d_2},\mC)
 =d(d_2+2-d)=d(1-d_1)\le 0 .
\]
Since $\F_{d_2}$ is non-dicritical at every point of $\Sing(\mC)$, each summand at a point of $\Sing(\mC)$ is nonnegative by \cite[Proposition 6]{Brunella97}. On the other hand, as observed after \eqref{eq:sumGSV}, every summand at a singular point of $\F_{d_2}$ lying on the smooth locus of $\mC$ is strictly positive. Since the sum is $d(1-d_1)\le0$, it vanishes. Thus $d_1=1$, $d=d_2+2$, and $\F_{d_2}$ has no singular points on the smooth locus of $\mC$. Moreover, by Proposition~\ref{prop:free} it has no singular points outside $\mC$. Since $\mC$ is invariant, we have $\Sing(\mC)\subseteq\Sing(\F_{d_2})$, and therefore the two singular sets coincide. In particular, $\F_{d_2}$ is non-dicritical along $\mC$.

By the equality case in Theorem~\ref{thm:carnicer}, $\mathcal F_{d_2}$ is logarithmic and is a generalized
curve at every singularity along $\mathcal C$,
and $\mathcal C$ contains all its local separatrices.

On the other hand, by Proposition~\ref{prop:free} we have
\begin{equation}\label{eq_1}
\tau(\mathcal F_{d_2},\mathcal C)
=d_2^2+d_2+1
=\mu(\mathcal F_{d_2}).
\end{equation}

Since
\[
\tau_p(\mathcal F_{d_2},\mathcal C)
\leq \mu_p(\mathcal F_{d_2})
\]
for every singular point of $\mathcal F_{d_2}$, equality
\eqref{eq_1} implies
\[
\mu_p(\mathcal F_{d_2})
=\tau_p(\mathcal F_{d_2},\mathcal C)
\]
for every $p\in\operatorname{Sing}(\mathcal C)$.

Now, according to \cite[Corollary B]{FS-GB-SM1},
we have
\begin{equation}\label{eq_2}
\mu_p(\mathcal F_{d_2})
-\tau_p(\mathcal F_{d_2},\mathcal C)
=
\mu_p(\mathcal C)-\tau_p(\mathcal C)
+\chi_p(\mathcal F_{d_2}).
\end{equation}

Since $\mathcal F_{d_2}$ is a generalized curve,
we have $\chi_p(\mathcal F_{d_2})=0$.
Consequently, by the pointwise equality above and \eqref{eq_2},
\[
\mu_p(\mathcal C)=\tau_p(\mathcal C)
\]
for every $p\in\operatorname{Sing}(\mathcal C)$.

By Saito's theorem, all singularities of
$\mathcal C$ are quasi-homogeneous.
Alternatively, once non-dicriticality along $\mC$, $d_1=1$ and $D=d-2$ are known, the conclusion follows from Corollary~\ref{cor:log}, whose right-hand side vanishes because $\Bour(\mC)=0$ and $d_1=1$.
\end{proof}

\begin{corollary}\label{cor:free-log}
Let $\mC=V(f)\subset\PP$ be a reduced curve of degree $d\ge3$ with $d_1=\mdr(f)>0$, and let $\F$ be a foliation of degree $d-2$ leaving $\mC$ invariant and non-dicritical at every point of $\Sing(\mC)$. Then the following conditions are equivalent.
\begin{enumerate}
\item[(i)] $\mC$ is free with exponents $(1,d-2)$.
\item[(ii)] $Z_{\F}\subset\mC$ as schemes.
\item[(iii)] $\Sing(\F)=\Sing(\mC)$ as sets and all singularities of $\mC$ are quasi-homogeneous.
\end{enumerate}
\end{corollary}
\begin{proof}
Let $D=d-2$. By Lemma~\ref{lem:syz}(i) we have $d_1\le D$. We first show that if
\begin{equation}\label{eq:free-log-zero}
\Bour(\mC)+(d_1-1)(d-2-d_1)=0,
\end{equation}
then (i) holds. Indeed, both summands are nonnegative, since $\Bour(\mC)\ge0$ by Theorem~\ref{thm:dPW}, $d_1\ge1$ and $d_1\le d-2$. Thus $\Bour(\mC)=0$, and $\mC$ is free by Theorem~\ref{thm:dPW}, and $d_1=1$ or $d_1=d-2$. Since $d_1+d_2=d-1$, in both cases the exponents are $1$ and $d-2$.

(i)$\Rightarrow$(ii) This is Proposition~\ref{prop:free} with $i=2$, since $d_2=d-2=D$.

(i)$\Rightarrow$(iii) Since $d_2=D$, the assertion follows from Theorem~\ref{thm:free}.

(ii)$\Rightarrow$(i) If $Z_{\F}\subset\mC$, then $\mu(\F)=\tau(\F,\mC)$. Thus \eqref{eq:free-log-zero} holds by Theorem~\ref{thm:residual}, since $(D-d_1)(D+d_1+1-d)=(d-2-d_1)(d_1-1)$.

(iii)$\Rightarrow$(i) Since $\Sing(\F)=\Sing(\mC)\subset\mC$, there are no singular points of $\F$ outside $\mC$. By Saito's theorem we have $\mu(\mC)=\tau(\mC)$. Therefore \eqref{eq:free-log-zero} follows from Corollary~\ref{cor:log}.
\end{proof}

Next we will give an example showing that the non-dicriticality assumption in Theorem~\ref{thm:free} cannot be dropped: a linear Jacobian syzygy alone does not force quasi-homogeneity.

\begin{example}\label{ex:nonQH}
Let $q=y^2-2xz$ and consider the curves
\[
\mC_k=V\bigl(x\,q\,(q+x^2)(q+2x^2)\cdots(q+(k-1)x^2)\bigr),\qquad k\ge2,
\]
formed by the tangent line $x=0$ and $k$ conics of the pencil generated by $q$ and $x^2$. The conics pairwise meet only at $p=[0:0:1]$, with intersection multiplicity four, and $x=0$ is their common tangent there; thus $p$ is the only singular point of $\mC_k$. The nilpotent linear field $X_1=x\partial_y+y\partial_z$ satisfies $X_1(x)=X_1(q)=0$, thus $d_1=1$ since $\mC_k$ is not a union of concurrent lines. For $k=2$, that is, for the quintic
\[
f=x\,(y^2-2xz)\,(y^2-2xz+x^2),
\]
we obtain the following statements, which are justified below.
\begin{itemize}
\item $\mC_2$ is free with exponents $(1,3)$ and $\tau(\mC_2)=13$;
\item $\mu_p(\mC_2)=14$ and $\tau_p(\mC_2)=13$, and therefore $p$ is not quasi-homogeneous;
\item a general element $X$ of $\Syz(J_f)_3$ has finite eigenscheme, and the induced foliation $\F$ of degree $3$ satisfies $\tau(\F,\mC_2)=13=\mu(\F)$, in accordance with Proposition~\ref{prop:free}.
\end{itemize}

By Theorem~\ref{thm:free}, every foliation of degree $d_2=3$ induced by a Jacobian syzygy and leaving $\mC_2$ invariant is dicritical at $p$. The curves $\mC_k$ are examples of odd P\l oski curves, and the curves formed by $k\ge2$ conics of the pencil, without the line $x=0$, are the even P\l oski curves (see \cite{BGL, D2,Ploski}).

For the special curves defined in \cite[equation (1.8)]{D2}, see \cite[Theorem 1.1 and equation (1.9)]{D2}. To treat arbitrary distinct parameters $\lambda_1,\ldots,\lambda_k$, we put
\[
 H(x,t)=x^\epsilon\prod_{j=1}^k(t+\lambda_jx^2),\qquad
 f=H(x,q),\qquad d=2k+\epsilon,\quad\epsilon\in\{0,1\}.
\]
Let us write $\mC=V(f)$ and $U=H_t(x,q)$. Then we have $f_y=2yU$ and $f_z=-2xU$. Since $f_x(0,0,z)=0$, there are homogeneous polynomials $Q,R$ of degree $d-2$ such that $f_x=xR-yQ$. For the quintic above we can take $Q=-y^3$ and $R=(f_x-y^4)/x$. Let $N=(0,x,y)$ and $Y=(2U,Q,R)$. Then we have
\[
 N\times Y=\nabla f,\qquad \det(E,N,Y)=d\,f.
\]
Thus $N$ and $Y$ are syzygies, and by Saito's criterion $\mC$ is free with exponents $(1,d-2)$. Moreover, the proof of Corollary~\ref{cor:gaps} shows that a general syzygy of degree $d-2$ has finite eigenscheme. In particular, for $k=2$ and $\epsilon=1$, we obtain the assertion about degree three. Now, two distinct conics generate the ideal $(q,x^2)$ at $p$, and their intersection multiplicity is four, and each conic meets $x=0$ with multiplicity two. Thus by freeness and the Milnor formula for a union of smooth branches, we have
\begin{align*}
 \tau_p(\mC)&=d^2-3d+3,\\
 \mu_p(\mC)&=2\left(4\binom{k}{2}+2k\epsilon\right)-(k+\epsilon)+1\\
            &=(d-1)^2-\lfloor d/2\rfloor .
\end{align*}

Therefore $\mu_p-\tau_p=\lceil d/2\rceil-2$, which is zero for $d=4$ and positive for $d\ge5$; for this family see also \cite[Example 3.5]{ABMR}. Therefore, for $d\ge5$, every foliation of degree $d-2$ leaving a P\l oski curve invariant is dicritical at $p$. Moreover, by \cite[Theorem 8.4]{BGL}, the P\l oski curves are the only free curves with a linear Jacobian syzygy and a singularity which is not quasi-homogeneous. Thus for a free curve $\mC$ with $d\ge5$, Theorem~\ref{thm:free} says that if $\F_{d_2}$ is non-dicritical at every singular point of $\mC$, then $d_1=1$ and $\mC$ is not a P\l oski curve. Note that Proposition~\ref{prop:unique} does not apply here, since $d_1=1$; in fact the global GSV sum $d(d_2+2-d)$ vanishes for these curves.
\end{example}

\begin{example}\label{ex:free-quartic-log}
In this example we check Theorem~\ref{thm:free} for a reducible quartic. Let
\[
h=xy(x-y),\qquad f=zh,
\]
and consider the two Jacobian syzygies
\[
V=x\partial_x+y\partial_y-3z\partial_z,
\qquad W=h_y\partial_x-h_x\partial_y.
\]
Since $\det(E,V,W)=-12f$, it follows from Saito's criterion that $\mC=V(f)$ is free with exponents $1,2$.

Let $a=\sqrt2$, $b=\sqrt3$ and $s=1+a+b$. The logarithmic form
\[
\eta=\frac{dx}{x}+a\frac{dy}{y}+b\frac{d(x-y)}{x-y}-s\frac{dz}{z}
\]
defines a foliation of degree two leaving $\mC$ invariant. Indeed, the coefficients of $f\eta$ are
\[
zy\bigl[(1+b)x-y\bigr],\quad
zx\bigl[ax-(a+b)y\bigr],\quad -sxy(x-y),
\]
and they have no common factor. By Lemma~\ref{lem:syz}, this foliation is induced by a Jacobian syzygy of degree two.

At the three nodes on $z=0$, the two residues are $-s$ and one of $1,a,b$. Their negative quotients are positive irrational numbers, thus these singularities are reduced and non-dicritical. After blowing up the triple point $[0:0:1]$ we obtain an exceptional component of residue $s$. At its three singular points the pairs of residues are $s,1$, $s,a$ and $s,b$, with negative eigenvalue quotients, and there are no other singular points over the triple point. Thus the foliation is non-dicritical along the whole curve.

We have $D=d_2=2$, $d=4=D+2$ and $d_1=1$. Moreover, the curve has one ordinary triple point and three nodes, and therefore all its singularities are quasi-homogeneous, in accordance with Theorem~\ref{thm:free}. Note also that by \eqref{eq:global-tau} we have $\tau(\F,\mC)=7=\mu(\F)$.
\end{example}

\begin{remark}
The inequality $d>2d_1$ is automatically satisfied
for a free curve with exponents $d_1\leq d_2$.
Indeed, since $d=d_1+d_2+1$, we have
\[
d\geq 2d_1+1>2d_1.
\]
This is the inequality that appears in Theorem~\ref{thm:dPW}.

The equality of sets in Theorem~\ref{thm:free} need not give equality of $Z_\F$ and $\Sigma_f$ as schemes. At the triple point of Example~\ref{ex:free-quartic-log}, in the chart $z=1$, the Jacobian ideal of the curve is
\[
 (2xy-y^2,x^2-2xy).
\]
The ideal of $Z_\F$ contains $(1+b)xy-y^2$. This quadric belongs to the displayed ideal only if $b=1$, as is seen by comparing terms of degree two. Here $b=\sqrt3$. Both schemes have length four at the point.
\end{remark}

\subsection{Free curves with a unique singular point}
The sign of the GSV-index gives a local obstruction to non-dicriticality. For a unique curve singularity, the global index formula determines this sign.

\begin{remark}\label{obs_dicritical}
 The GSV-index of a foliation $\F$ provides some of its geometric properties. For instance, by \cite[Proposition 6]{Brunella97}, if $\mC$ is a reduced invariant curve germ at $p$, possibly with several branches, and $\gsv_p(\F,\mC) < 0$, then $\F$ is dicritical, that is, it admits infinitely many separatrices through $p$.
 \end{remark}

\begin{proposition}\label{prop:unique}
     Let $\mC$ be a reduced plane curve of degree $d$ with a unique singular point $p$. If a foliation $\F$ of degree $D<d-2$ leaves $\mC$ invariant, then
\[
 \gsv_p(\F,\mC)\le d(D+2-d)<0 .
\]
In particular $\F$ is dicritical at $p$.
For a free curve with exponents $d_2\geq d_1>1$, this applies to every foliation of degree $d_i$ leaving the whole curve invariant, for $i=1,2$.
 \end{proposition}
\begin{proof}
At a smooth point of an invariant curve the GSV-index is nonnegative. Indeed, in local coordinates with the curve defined by $v=0$, an invariant vector field has the form $A(u,v)\partial_u+vB(u,v)\partial_v$. Its GSV-index along the curve is the vanishing order of $A(u,0)$.

Since $p$ is the only singular point of $\mC$, the global GSV-index formula gives $\gsv_p(\F,\mC)\le d(D+2-d)<0$ when $D<d-2$. By Remark~\ref{obs_dicritical} we have the first assertion. For a free curve and $D=d_i$ we obtain
\[
\gsv_p(\F_{d_i},\mC)
\le d(d_i+2-d)=d(1-d_j)<0,
\qquad \{i,j\}=\{1,2\}.
\]
Here we used $d=1+d_1+d_2$ and $d_j>1$. Remark~\ref{obs_dicritical} implies that the foliation is dicritical at $p$.
\end{proof}

\begin{remark}
The existence of a dicritical singularity of $\F_{d_i}$ somewhere on $\mC$ does not require the uniqueness of the singular point: for any free curve with $d_j\ge2$ one has $d=d_i+d_j+1>d_i+2$, and by Theorem~\ref{thm:carnicer}(i) $\F_{d_i}$ is dicritical at some point of $\mC$. We use the uniqueness assumption in Proposition~\ref{prop:unique} to locate this dicritical point at the singular point $p$.

Even without uniqueness, if $D<d-2$ at least one negative summand in \eqref{eq:sumGSV} occurs at a singular point of $\mC$. Thus there is a dicritical point in $\Sing(\mC)$.
\end{remark}
  \begin{example}
    Let $\mC=V(f)$ be a curve of degree $d=5$ in $\mathbb{CP}^2$, where $f=x(x^3z+x^2y^2+y^4)$. We have that $\mC$ is free with $\mdr(\mC)=d_1=2$, $d_2=2$, and $d=5>2 d_1=4$. Note that $\mC$ has a unique singularity $p=[0:0:1]$, since $f_z=x^4$ and $f_x(0,y,z)=y^4$. Since the two exponents coincide, we denote the foliations by $\F_1$ and $\F_2$, according to the chosen field.
    Note that \[\F_1: X_1=4x^2\partial_x-xy\partial_y-(10y^2+16xz)\partial_z\] and \[\F_2: X_2=-8xy\partial_x+(5x^2+2y^2)\partial_y+(-10xy+32yz)\partial_z.\]

    We can check that $X_1(f)=X_2(f)=0$ and $\det(E,X_1,X_2)=100f$, thus $\{X_1,X_2\}$ is a basis of $\Syz(J_f)$ by Saito's criterion, and that the coefficients of $\omega_{X_1}$ and $\omega_{X_2}$ have no common factor. The germ $x^3+x^2y^2+y^4=0$ in the chart $z=1$ has Milnor number six, since its derivatives are $x(3x+2y^2)$ and $2y(x^2+2y^2)$, whose intersection multiplicity is $1+2+1+2=6$. Its intersection with $x=0$ has multiplicity four, and therefore $\mu_p(\mC)=6+8-1=13$. We also have
    $\mu(\mC)=13$, $\tau(\mC)=12$, $\mu(\F_i)=7$ and $\tau(\F_i,\mC)=7$, for $i=1,2$. Summing \eqref{eq:tauGSV} over $\Sing(\F_i)\cap\mC$ we obtain
    \[
    \sum_{q\in\Sing(\F_i)\cap\mC}\gsv_q(\F_i,\mC)=\tau(\F_i,\mC)-\tau(\mC)=7-12=-5 .
    \]
    Since the indices at smooth points of $\mC$ are nonnegative, $\gsv_p(\F_i,\mC)\le-5<0$, and $\F_i$ has a dicritical singularity at $p$ by Remark~\ref{obs_dicritical}.

In fact, the two local indices can be computed exactly. Up to a common nonzero constant, the coefficient triples of the two projective forms are
\begin{align*}
 &(y(3xz+2y^2),-2x(2xz+y^2),x^2y),\\
 &(x^2z+2xy^2-6y^2z,-2xy(x-4z),-x(x^2+2y^2)).
\end{align*}
In the chart $z=1$ the local singular ideals of $\F_1$ and $\F_2$ at $p$ are
\[
 I_1=(x(2x+y^2),y(3x+2y^2)),\qquad
 I_2=(xy,x^2-6y^2+2xy^2),
\]
since $x-4$ is a unit. By additivity of intersection multiplicities we obtain
\[
 \mu_p(\F_1)=1+2+1+2=6,\qquad \mu_p(\F_2)=2+2=4 .
\]
By Proposition~\ref{prop:free}, $Z_{\F_i}\subset\mC$ scheme-theoretically, and $\tau_p(\F_i,\mC)=\mu_p(\F_i)$. Consequently by \eqref{eq:tauGSV} we have
\[
 \gsv_p(\F_1,\mC)=-6,\qquad \gsv_p(\F_2,\mC)=-8 .
\]
The global sum is $-5$ for both foliations. The remaining contributions at smooth points of $\mC$ are therefore $1$ and $3$, respectively.
 \end{example}

\section*{Declarations}

\subsection*{AI usage} In this work, we utilized generative AI, specifically Claude (by Anthropic), in the versions available as of December 2026, including Claude Fable 5.2. During the research phase, the tool was employed to conduct literature searches and cross-references, perform symbolic calculations, and develop computational algebra scripts to verify examples. During the drafting phase, it was used to refine the English language and the style of the text. All content was verified by the authors, who assume full responsibility for the final version of this article.

\subsection*{Conflict of interest} On behalf of all authors, the corresponding author states that there is no conflict of interest.

\end{document}